\documentclass[11pt]{article}

\usepackage[left=2.4cm,right=2.4cm,top=2.3cm,bottom=2.3cm]{geometry}
\usepackage{amsmath,amssymb}

\usepackage{amsthm}

\numberwithin{equation}{section}

\usepackage{enumitem,color}
\usepackage{hyperref}

\usepackage{multirow,booktabs}

\usepackage{graphicx}

\usepackage{verbatim}

\newtheorem{theorem}{Theorem}[section]
\newtheorem{lemma}[theorem]{Lemma}

\newtheorem{remark}[theorem]{Remark}
\newtheorem{corollary}[theorem]{Corollary}

\newcommand{\p}{\partial}

\title{Nonuniform L2-1$_{\sigma}$ scheme and its error estimate for the variable-exponent subdiffusion equation}

\author{
Wenlin Qiu\thanks{School of Mathematics, Yunnan Normal University, Kunming 650500, China; Yunnan Key Laboratory of Modern Analytical Mathematics and Applications, Yunnan Normal University, Kunming 650500, China. Email: qwllkx12379@163.com.}
\and Kexin Li\thanks{Corresponding author. School of Statistics and Mathematics, Yunnan University of Finance and Economics, Kunming 650221, China. Email: likx1213@163.com.}
\and Yiqun Li\thanks{Corresponding author. School of Mathematics and Statistics, Wuhan University, Wuhan 430072, China. Email: YiqunLi24@outlook.com.}
\and Hao Zhang\thanks{School of Mathematics and Statistics, Hunan Normal University, Changsha, Hunan 410081, China. Email: zhangh1117@yeah.net.}
}

\date{}

\begin{document}

\maketitle
  
\begin{abstract}
We develop and analyze the fully discrete nonuniform L2-1$_{\sigma}$ method for the variable-exponent subdiffusion equation. To handle the variable exponent which destroys the monotonicity and positive-definiteness of the constant-order analog, we employ a perturbation reformulation to transform the original equation into an equivalent constant-exponent subdiffusion model and an additional convolution correction with a weakly singular kernel.  The Caputo term is discretized by the nonuniform L2-1$_{\sigma}$ formula, and the convolution term is approximated by the high-order interpolation quadrature rule at the same shifted time levels. Combining discrete complementary convolution kernels with refined estimates for the convolution quadrature, we establish the stability and the fully discrete error estimate for the scheme.  In particular, for the grading parameter $r\geq 2/\alpha(0)$, we prove that the method attains temporal accuracy of second order up to a mild logarithmic factor, together with the optimal second-order spatial accuracy of the linear finite element approximation, which improves upon the temporal convergence order $2-\alpha(0)$ of the nonuniform L1 discretizations by [Qiu et al., J. Sci. Comput., to appear]. Numerical experiments are carried out to confirm the theoretical analysis.
\end{abstract}

\section{Introduction}
We consider the subdiffusion equation with the time-varying variable exponent, which provides accurate descriptions of challenging physical phenomena such as the crossover dynamics  of the multiscale diffusion regimes   for anomalous transport in heterogeneous porous media \cite{Jeon,LiMMS}
\begin{align}
   & {}^c\partial_t^{\alpha(t)} u(x,t) - \Delta u(x,t)  = f(x,t), \quad (x,t) \in \Omega \times (0, T], \label{eq1.1} \\
   & u(x,0) = u_0(x), \quad x \in \Omega, \qquad
     u(x,t) = 0, \quad (x,t) \in \partial\Omega \times (0, T]. \label{eq1.2}
\end{align}
Here $\Omega\subset\mathbb{R}^{d}$ ($1\le d\le3$) is a bounded domain with smooth boundary $\partial\Omega$, and $u_0$ and $f$ denote the prescribed initial data and source term, respectively. The variable-exponent Caputo derivative with $0<\alpha(t)<1$ is defined by \cite{Jin,LorHar,Pod}
\begin{align}\label{yq1}
    {}^c\partial_t^{\alpha(t)} v(x,t)
    := \beta_{1-\alpha(t)} * \partial_t v
    = \int_{0}^{t}
    \frac{(t-s)^{-\alpha(t-s)}}{\Gamma(1-\alpha(t-s))}
    \partial_s v(x,s)\,ds,
\end{align}
where $*$ denotes convolution, $\beta_{\nu}(t):=t^{\nu-1}/\Gamma(\nu)$, and $\Gamma(\cdot)$ is the Euler Gamma function. 

In the literature, several investigations have been conducted on both the mathematical analysis \cite{SunCha,VanHen,ZhengMMS} and numerical approximations  \cite{FanHu,FuZhu,GarGiu} for the variable-exponent models. Specifically, Alikhanov developed the difference approximations for variable exponent equations \cite{AlikVar2012}  with the space-dependent variable exponent, which could be treated as its constant-exponent analog from the numerical analysis point of view. In addition, \cite{HuangZhangZheng} 
considered the L2-1$_\sigma$ discretization for the subdiffusion model with the nonconvolution variable-exponent operator, in which the fractional order $\alpha(\cdot)$ depends on the current time $t$ but is independent of the history variable $s$.  In other words, the exponent remains constant throughout the corresponding history integral for the fixed $t$. It differs from \eqref{yq1} in which the exponent is evaluated at the lag variable $t-s$ and varies throughout the whole history integral. Moreover, the kernel $\beta_{1-\alpha(t)}$ is generally neither positive definite nor monotone, such that energy arguments and discrete convolution techniques developed for the constant-order analogues cannot be directly applied. 

To address the aforementioned challenges,  the work \cite{Zheng} introduced two equivalent reformulations to facilitate the analysis for \eqref{eq1.1}-\eqref{eq1.2}, i.e.,  \textit{convolution transform} and   \textit{perturbation argument}. The convolution route induces an integro-differential equation, and the numerical analysis gives the temporal rate $O\bigl(N^{-(3\alpha_0/2+1/2)}\bigr)$ with $\alpha_0:=\alpha(0)$, which degenerates to  $O(N^{-1/2})$ as $\alpha_0\to0^+$ \cite{Liu,Zheng}. In addition, the work \cite{Qiu1} employs the perturbation method to separate a constant-exponent Caputo derivative from the effect of the varying exponent and to represent the remaining part by an additional weakly singular memory term. Throughout this work, we assume that $\alpha(t)$ is a smooth variable exponent with $$0<\alpha_*\leq\alpha(t)\leq \alpha^*<1, \quad |\alpha'(t)|+|\alpha''(t)|\leq Q$$  for some  $Q>0$ on $[0 ,T]$. In addition, we assume the following regularity estimates hold for the solution to \eqref{eq1.1}--\eqref{eq1.2}
\begin{align}\label{regu}
    \|\partial_t \Delta u\| \leq Ct^{\alpha_0-1},
    \quad
    \|\partial_t^2 \Delta u\| \leq Ct^{\alpha_0-2},
    \quad
    \|\partial_t^3 u\| \leq Ct^{\alpha_0-3},
    \quad t\in(0,T].
\end{align}
Based on these assumptions, the equivalent transformed model could be presented as follows
\begin{align}\label{VEPDE}
  & {}^c\partial_t^{\alpha_0}u(x,t)
 + (\widetilde{g}' * u)(x,t)
 - \Delta u(x,t)
 = F(x,t), \quad (x,t) \in \Omega \times (0, T], \\
 & u(x,0) = u_0(x), \quad x \in \Omega, \qquad
   u(x,t) = 0, \quad (x,t) \in \partial\Omega \times (0, T], \nonumber
\end{align}
where $F:=f+\widetilde{g}\,u_0$ and
\begin{equation*}
\widetilde{g}(t)
= \int_0^t
\frac{t^{-\alpha(z)}}{\Gamma(1-\alpha(z))}
\Big[-\alpha'(z)\ln t+\bar{\gamma}(1-\alpha(z))\alpha'(z)\Big] \,dz
\end{equation*}
with $\bar{\gamma}(q):=\Gamma'(q)/\Gamma(q)$. The perturbation kernel satisfies
\begin{align}\label{qq1}
  |\widetilde{g}^{(m)}(t)|
  \leq C t^{1-\alpha_0-m}(1+|\ln t|),
  \quad t\to0^+,\quad m=0,1,2.
\end{align}
In this case, the developed techniques for constant-exponent subdiffusion models could be applied to \eqref{VEPDE} \cite{Alik,Stynes19JSC,Quan,ShenZengStynes}. Based on this equivalent reformulation, the error estimate for the nonuniform L1 method was analyzed in \cite{Qiu1} with the temporal accuracy of order $O\bigl(N^{-\min\{2-\alpha_0,r\alpha_0\}}\bigr)$, which recovers the optimal L1 behavior known for the constant-exponent subdiffusion equation and removes the suboptimality of the earlier convolution-based estimate \cite{Zheng}. However, it also identifies the remaining accuracy barrier: even under a sufficiently strong mesh grading, the L1 formula is limited to the maximal order $2-\alpha_0<2$. It is therefore natural to ask whether the same perturbation framework can support a genuinely higher-order time discretization while retaining rigorous control of both the initial singularity and the additional memory correction.

In this work, we follow \cite{Alik} to approximate the constant-exponent Caputo derivative by the nonuniform Alikhanov L2-1$_\sigma$  formula and develop a high-order interpolation quadrature rule for the weakly singular convolution correction at the same shifted time levels. 
The main difficulties arise in two aspects. The first is to construct an approximation scheme for the weakly singular convolution correction that preserves high-order accuracy despite the initial singularity while keeping the quadrature weights computationally feasible. The second is to analyze the resulting complicated scheme when the perturbation kernel $\widetilde{g}'$ lacks positivity and monotonicity. To resolve the above challenges, we combine the constant interpolation on the first time interval with the piecewise linear interpolation on the subsequent shifted intervals to discretize the convolution term with   quadrature weights represented by interval endpoint values of the first and second antiderivatives of the singular kernel $\widetilde{g}'$,  and thus the direct integration of the singular kernel function could be avoided. In addition, we combine the discrete energy inequality for the Alikhanov formula with the coercivity of the diffusion operator to absorb the current-time contribution of the convolution correction into the diffusion term under a sufficiently small time step, and its remaining history contributions are bounded by a nonnegative discrete convolution sequence whose sum is uniformly bounded with respect to the temporal mesh, based on which the discrete fractional Gr\"onwall inequality could be applied. Furthermore, we  estimate  temporal discretization errors within the complementary convolution framework \cite{Liao,Liao1} to establish the higher-order convergence of the proposed scheme. Under sufficiently strong mesh grading, we prove the quasi-optimal second-order accuracy in time, up to a logarithmic factor, together with the standard second-order spatial accuracy of linear finite elements, which improves the nonuniform L1 results in \cite{Qiu1}. Numerical experiments are carried out to substantiate the theoretical findings.

The remainder of the paper is organized as follows. Section~\ref{sec3} constructs the nonuniform L2-1$_\sigma$ scheme and establishes stability of the time-discrete problem. Section~\ref{sec4} derives the quadrature and truncation-error estimates and proves convergence of the time-discrete and fully discrete schemes. Section~\ref{sec5} presents numerical experiments that confirm the predicted convergence behavior. Throughout the paper, $C$ denotes a generic positive constant independent of the spatial and temporal mesh sizes and may take different values at different occurrences.

\section{Construction and discrete stability of the L2-1$_{\sigma}$ scheme}
\label{sec3}

This section presents the construction of the L2-1$_{\sigma}$ scheme for the reformulated problem \eqref{VEPDE} and establishes its stability estimate.

\subsection{Construction of the L2-1$_{\sigma}$ scheme}

We first introduce several notations that will be used throughout the analysis. Let $N$ be a positive integer.  Define the graded temporal mesh \cite{Kop,KopMen,Quan} by
\begin{equation}\label{mesh}
      t_n = T\Big(\frac{n}{N}\Big)^{r}=(n\tau)^r, \quad
      \tau=\frac{T^{1/r}}{N}, \quad 0\le n\le N,
\end{equation}
where $r\geq1$ is the grading parameter, and the time-step sizes are denoted by $\tau_n=t_n-t_{n-1}$. For an offset parameter $\vartheta=\alpha_0/2\in(0,1/2)$, we define the time level
\[
t_{n-\vartheta}:=\vartheta t_{n-1}+(1-\vartheta)t_n,
\]
 the local mesh ratios $\rho_n:=\frac{\tau_n}{\tau_{n+1}}$ with $1\le n\le N-1$, and let $\max_{1\le n\le N-1}\rho_n =: \rho \leq \frac{7}{4}$. Let $u^n:=u(x,t_n)$ and $\delta_{\tau}u^n:=u^n-u^{n-1}$. Evaluating \eqref{VEPDE} at $t=t_{n-\vartheta}$ yields
\begin{equation}\label{qwl03_new}
  {}^c\partial_t^{\alpha_0}u(x,t_{n-\vartheta}) + (\widetilde g' * u)(x,t_{n-\vartheta})
  -\Delta u(x,t_{n-\vartheta})
  = F(x,t_{n-\vartheta}).
\end{equation}
We then discretize the three terms from the left-hand side of \eqref{qwl03_new}. To this end, we introduce
\[
u^{n-\vartheta}:=\vartheta u^{n-1}+(1-\vartheta)u^n .
\]

\textbf{Step 1:} We employ Alikhanov's L2-1$_{\sigma}$ formula \cite{Alik} to approximate
${}^c\partial_t^{\alpha_0}u(x,t_{n-\vartheta})$, which takes the form
\begin{equation*}
(D_N^{\alpha_0} u)^{n-\vartheta}
= \tilde{a}_0^{(n)}\delta_\tau u^n
+\sum_{k=1}^{n-1}
\Bigl(
\tilde{a}_{n-k}^{(n)}\delta_\tau u^k
+\rho_k\tilde{b}_{n-k}^{(n)}\delta_\tau u^{k+1}
-\tilde{b}_{n-k}^{(n)}\delta_\tau u^k
\Bigr)
:=\sum_{k=1}^{n}A_{n-k}^{(n)}\delta_\tau u^k ,
\end{equation*}
where the coefficients $\tilde{a}_{n-k}^{(n)}$ and $\tilde{b}_{n-k}^{(n)}$ are defined by \cite{Liao2}
\begin{equation*}
\tilde{a}_{n-k}^{(n)}
:=\frac{1}{\tau_k}
\int_{t_{k-1}}^{\min\{t_k,t_{n-\vartheta}\}}
\beta_{1-\alpha_0}(t_{n-\vartheta}-s)\,ds,
\quad 1\le k\le n,
\end{equation*}
and
\begin{equation*}
\tilde{b}_{n-k}^{(n)}
:=\frac{2}{\tau_k(\tau_k+\tau_{k+1})}
\int_{t_{k-1}}^{t_k}
(s-t_{k-\frac12})
\beta_{1-\alpha_0}(t_{n-\vartheta}-s)\,ds,
\quad 1\le k\le n-1 .
\end{equation*}
The coefficients $A_{n-k}^{(n)}$ are given by
\begin{equation*}
A_{n-k}^{(n)}
:=
\begin{cases}
\tilde{a}_{0}^{(n)}+\rho_{n-1}\tilde{b}_{1}^{(n)}, & k=n,\\
\tilde{a}_{n-k}^{(n)}
+\rho_{k-1}\tilde{b}_{n-k+1}^{(n)}
-\tilde{b}_{n-k}^{(n)}, & 2\le k\le n-1,\\
\tilde{a}_{n-1}^{(n)}-\tilde{b}_{n-1}^{(n)}, & k=1,
\end{cases}
\end{equation*}
for $n\ge2$, while $A_0^{(1)}:=\tilde{a}_0^{(1)}$ for $n=1$. Based on \eqref{regu}, the associated local truncation error is given by \cite{Stynes19JSC,Stynes22JSC}
\begin{align}\label{trunc}
(R_1)^n
=(D_N^{\alpha_0}u)^{n-\vartheta} - {}^c\partial_t^{\alpha_0}u(x,t_{n-\vartheta}) = O\left( t_{n-\vartheta}^{-\alpha_0}\,N^{-\min\{3-\alpha_0, \, r\alpha_0\}} \right),
\quad n\geq 1.
\end{align}

\textbf{Step 2:} We next employ an interpolation quadrature rule to discretize the convolution term in \eqref{qwl03_new}. For $t=t_{n-\vartheta}$, we first split the integral into the first subinterval and the remaining history intervals as follows
\begin{equation}\label{eq:2.8}
\begin{split}
(\tilde{k}*u)(x,t_{n-\vartheta})
&=\int_{0}^{t_{1-\vartheta}}
\tilde{k}(t_{n-\vartheta}-s)u(x,s)\,ds
+\sum_{j=2}^{n}
\int_{t_{j-\vartheta-1}}^{t_{j-\vartheta}}
\tilde{k}(t_{n-\vartheta}-s)u(x,s)\,ds \\
&=: \Pi_1^n + \Pi_2^n, \quad n \geq 1,
\end{split}
\end{equation}
where $\tilde{k}(t) :=\widetilde{g}'(t)$ and $\Pi_2^1=0$. We then approximate two terms of the right-hand side of \eqref{eq:2.8}.

(I) For the first term, we use the piecewise constant interpolation to obtain
\begin{align*}
  \Pi_1^n = \omega_{n-\vartheta} u^{1-\vartheta} + (R_{2})^n, \quad n\geq 1,
\end{align*}
where the weight
\begin{equation}\label{weight1}
\begin{split}
     \omega_{n-\vartheta} & := \int_{0}^{t_{1-\vartheta}} \tilde{k}(t_{n-\vartheta}-s)ds = \widetilde{g}(t_{n-\vartheta})-\widetilde{g}(t_{n-\vartheta}-t_{1-\vartheta}).
\end{split}
\end{equation}
For the first interval $I_1 = [0,t_{1-\vartheta}]$, since
$u^{1-\vartheta}=\vartheta u^0+(1-\vartheta)u^1$,
we have
\[
u(x,s)-u^{1-\vartheta}
=
\int_0^{t_1}P_1(s;\theta)\p_\theta u(x,\theta)d\theta ,
\]
where
\begin{equation*}
P(s;\theta)=
\begin{cases}
\vartheta, & 0\leq\theta\leq s,\\[1mm]
-(1-\vartheta), & s<\theta\leq t_1 .
\end{cases}
\end{equation*}
Thus, we have
\begin{equation}\label{eq:R2}
(R_{2})^n
=
\int_0^{t_{1-\vartheta}}
\tilde{k}(t_{n-\vartheta}-s)
\left(
\int_0^{t_1}P(s;\theta)\p_\theta u (x,\theta)d\theta
\right)ds .
\end{equation}

(II) For the second term, we use the following linear interpolation formula on the remaining intervals
$I_j=[t_{j-\vartheta-1},t_{j-\vartheta}]$ with $j\ge2$
\[
  \Lambda_j u(x,s) = p_j(s) \, u^{j-\vartheta-1} + [1-p_j(s)] \, u^{j-\vartheta}
\]
with $p_j(s):=\frac{t_{j-\vartheta} - s}{\delta_j}$ and $\delta_j:=t_{j-\vartheta}-t_{j-\vartheta-1}$ to yield
\begin{align*}
  \Pi_2^n & = \sum_{j=2}^{n}
\int_{t_{j-\vartheta-1}}^{t_{j-\vartheta}}
\tilde{k}(t_{n-\vartheta}-s) \Lambda_j u(x,s)\,ds  + (R_{3})^n \\
 & = \sum_{j=1}^{n} \chi_{n,j} \, u^{j-\vartheta} + (R_{3})^n, \quad n\geq 2,
\end{align*}
where the weights
\begin{equation}\label{eq2.10}
\chi_{1,j} = 0, \quad
\chi_{n,j}
:=
\begin{cases}
\displaystyle
w_{n,2}^1,
& j=1,
\\[1mm]
\displaystyle
w_{n,j+1}^1
+
w_{n,j}^2,
& 2\leq j\leq n-1,
\\[1mm]
\displaystyle
w_{n,n}^2,
& j=n,
\end{cases}
\quad n\geq 2
\end{equation}
with
\begin{align*}
   w_{n,j}^1 & = \int_{t_{j-\vartheta-1}}^{t_{j-\vartheta}} \tilde{k}(t_{n-\vartheta}-s) \, p_j(s) ds \\
   & =  \widetilde{g}(t_{n-\vartheta}-t_{j-\vartheta-1}) - \frac{1}{\delta_j} \int_{t_{j-\vartheta-1}}^{t_{j-\vartheta}} \widetilde{g}(t_{n-\vartheta}-s)ds \\
  & = \widetilde{g}(t_{n-\vartheta}-t_{j-\vartheta-1}) - \frac{1}{\delta_j} \Big[  \widetilde{y}(t_{n-\vartheta}-t_{j-\vartheta-1}) - \widetilde{y}(t_{n-\vartheta}-t_{j-\vartheta}) \Big], \quad 2\leq j \leq n
\end{align*}
and
\begin{align*}
   w_{n,j}^2 & = \int_{t_{j-\vartheta-1}}^{t_{j-\vartheta}} \tilde{k}(t_{n-\vartheta}-s) \, \left[1- p_j(s)\right] ds \\
    & = \frac{1}{\delta_j} \int_{t_{j-\vartheta-1}}^{t_{j-\vartheta}} \widetilde{g}(t_{n-\vartheta}-s)ds -  \widetilde{g}(t_{n-\vartheta}-t_{j-\vartheta}) \\
  & = \frac{1}{\delta_j} \Big[  \widetilde{y}(t_{n-\vartheta}-t_{j-\vartheta-1}) - \widetilde{y}(t_{n-\vartheta}-t_{j-\vartheta}) \Big] - \widetilde{g}(t_{n-\vartheta}-t_{j-\vartheta}), \quad 2\leq j \leq n,
\end{align*}
in which we used $\displaystyle \widetilde{y}(t):= \int_{0}^{t}\widetilde{g}(s)ds$, thus $\widetilde{g}(t)=\widetilde{y}'(t)$, and the explicit expression for $\widetilde{y}(t)$ is derived in the Appendix. Next, we give the specific form of the truncation error $(R_{3})^n$.

\vskip 1mm
Define the following interpolation operator:
\[
   \Pi_j u(x,s) = p_j(s) \, u(x,t_{j-\vartheta-1}) + [1-p_j(s)] \, u(x,t_{j-\vartheta}).
\]
Therefore, we obtain
\begin{align*}
    u(x,s) - \Lambda_j u(x,s) & = \left[ u(x,s) - \Pi_j u(x,s) \right]  + \left[ \Pi_j u(x,s) - \Lambda_j u(x,s) \right]  \\
     & =  \int_{t_{j-\vartheta-1}}^{t_{j-\vartheta}} K(s;\theta) \p_{\theta}^2 u(x,\theta)d\theta  +  \left[ \Pi_j u(x,s) - \Lambda_j u(x,s) \right], \quad 2\leq j\leq n,
\end{align*}
where the Peano kernel
\begin{equation}\label{eq:Kj}
K(s;\theta)=
\begin{cases}
\displaystyle
\frac{(\theta-t_{j-\vartheta-1})(s-t_{j-\vartheta})}{\delta_j},
& t_{j-\vartheta-1}\leq\theta\leq s,\\[3mm]
\displaystyle
\frac{(\theta-t_{j-\vartheta})(s-t_{j-\vartheta-1})}{\delta_j},
& s<\theta\leq t_{j-\vartheta}
\end{cases}
\end{equation}
and
\begin{equation*}
\begin{aligned}
& \Pi_j u(x,s) - \Lambda_j u(x,s)
\\
&=
p_j(s)\left(
\int_{t_{j-2}}^{t_{j-\vartheta-1}}
\vartheta (t_{j-2}-\theta)\p_\theta^2 u(x,\theta)\,d\theta
-
\int_{t_{j-\vartheta-1}}^{t_{j-1}}
(1-\vartheta)(t_{j-1}-\theta)\p_\theta^2 u(x,\theta)\,d\theta
\right) \\
&+[1-p_j(s)]
\left( \int_{t_{j-1}}^{t_{j-\vartheta}}
\vartheta (t_{j-1}-\theta)\p_\theta^2 u(x,\theta)\,d\theta
-
\int_{t_{j-\vartheta}}^{t_j}
(1-\vartheta)(t_j-\theta)\p_\theta^2 u(x,\theta)\,d\theta \right).
\end{aligned}
\end{equation*}
Hence, the quadrature error can be decomposed as
\begin{equation*}
(R_3)^n=(R_{31})^n+(R_{32})^n, \quad n\geq 2,
\end{equation*}
where
\begin{equation*}
\begin{aligned}
(R_{31})^n
=&
\sum_{j=2}^{n}
\int_{t_{j-\vartheta-1}}^{t_{j-\vartheta}}
\tilde{k}(t_{n-\vartheta}-s)
\left(
\int_{t_{j-\vartheta-1}}^{t_{j-\vartheta}}
K(s;\theta)\p_{\theta}^2 u (x,\theta)d\theta
\right)ds ,
\end{aligned}
\end{equation*}
and
\begin{equation*}
\begin{aligned}
(R_{32})^n
=&
\sum_{j=2}^{n}
\int_{t_{j-\vartheta-1}}^{t_{j-\vartheta}}
\tilde{k}(t_{n-\vartheta}-s) \left[ \Pi_j u(x,s) - \Lambda_j u(x,s) \right] ds.
\end{aligned}
\end{equation*}

Therefore, the quadrature error associated with \eqref{eq:2.8} is defined by
\begin{equation}\label{eq:2.10}
\begin{aligned}
(R_2)^n + (R_3)^n
:=&(\tilde{k}*u)(x,t_{n-\vartheta})
- \Big( \omega_{n-\vartheta}u^{1-\vartheta} + \sum_{j=1}^{n}\chi_{n,j}u^{j-\vartheta} \Big), \quad n\geq 1.
\end{aligned}
\end{equation}

\textbf{Step 3:} We finally approximate the term $\Delta u(x,t_{n-\vartheta})$ from \eqref{qwl03_new}. Through Taylor's expansion with integral remainder, we have
\begin{equation}\label{laperr}
\begin{aligned}
(R_4)^n :=\Delta u(x,t_{n-\vartheta})-\Delta u^{n-\vartheta}
& =\vartheta
\int_{t_{n-1}}^{t_{n-\vartheta}}
(t_{n-1}-\theta)
\partial_{\theta}^{2}\Delta u(x,\theta)\,d\theta
\\
&-
(1-\vartheta)
\int_{t_{n-\vartheta}}^{t_n}
(t_n-\theta)
\partial_{\theta}^{2}\Delta u(x,\theta)\,d\theta .
\end{aligned}
\end{equation}

\vskip 2mm
Substituting \eqref{trunc} and \eqref{eq:2.10} into \eqref{qwl03_new} yields
\begin{equation}\label{qwl010}
  \begin{split}
      (D_N^{\alpha_0} u)^{n-\vartheta} + \omega_{n-\vartheta}u^{1-\vartheta} + \sum\limits_{j=1}^{n} \chi_{n,j} \, u^{j-\vartheta}  - \Delta u^{n-\vartheta} = F^{n-\vartheta} + R^{n-\vartheta}, \quad n = 1,2,\cdots,N,
  \end{split}
\end{equation}
where $F^{n-\vartheta}=F(x,t_{n-\vartheta})$ and $R^{n-\vartheta}=(R_1)^n-(R_2)^n-(R_3)^n+(R_4)^n$.

Upon neglecting the truncation error $R^{n-\vartheta}$ and replacing the exact solution $u^n$ by the corresponding numerical approximation $U^n$, we derive the following time-semidiscrete scheme
\begin{align}
    & (D_N^{\alpha_0} U)^{n-\vartheta} + \omega_{n-\vartheta}U^{1-\vartheta} + \sum\limits_{j=1}^{n} \chi_{n,j} \, U^{j-\vartheta}  - \Delta U^{n-\vartheta} = F^{n-\vartheta}, \quad n = 1,2,\cdots,N,   \label{qwl011} \\
    & U^0 = u_0. \label{qwl012}
\end{align}

\subsection{Stability of L2-1$_{\sigma}$ scheme}

In this subsection, we establish the stability of the time-semidiscrete
L2-1$_{\sigma}$ scheme \eqref{qwl011}--\eqref{qwl012}. As in \cite{Liao,Liao1}, we introduce the complementary discrete convolution kernel
\begin{equation}\label{doc}
   P_{n-k}^{(n)} = \frac{1}{A_0^{(k)}}
  \begin{cases}
    1, & k=n, \\
    \sum\limits_{j=k+1}^{n}\left( A_{j-k-1}^{(j)} - A_{j-k}^{(j)}  \right)P_{n-j}^{(n)}, & k= 1,2,\cdots,n-1.
  \end{cases}
\end{equation}

The following lemmas will be used in the subsequent analysis.

\begin{lemma}[\cite{Liao1,Liao2}]\label{lem01}
Let $\{P_{n-k}^{(n)}\}_{k=1}^{n}$ be the complementary discrete convolution
kernel defined by \eqref{doc}. Then the following assertions hold.

\begin{itemize}
\item[(i)]
For $1\le k\le n$, the kernel satisfies the discrete orthogonality relation $\sum_{j=k}^{n}
P_{n-j}^{(n)}A_{j-k}^{(j)}
=1$.

\item[(ii)]
For $q=0,1$ and $1\le n\le N$, there exists a constant $\pi_A=\frac{11}{4}$ such that
\[
\sum_{k=1}^{n}
P_{n-k}^{(n)}
\beta_{1+q\alpha_0-\alpha_0}(t_k)
\le
\pi_A \, \beta_{1+q\alpha_0}(t_n).
\]
\end{itemize}
\end{lemma}

\begin{lemma}[\cite{Liao1,Liao2}](Discrete fractional Gr\"onwall inequality) \label{alikgronwall}
Let $\{\lambda_l\}_{l=0}^{N-1}$ be a non-negative sequence satisfying that $\sum_{l=0}^{N-1}\lambda_l\le\lambda_*$, where $\lambda_*$ is independent of the time steps. Assume that the non-negative sequence $\{v^n\}_{n=0}^N$ satisfies
\begin{equation}\nonumber
\sum_{k=1}^{n}A_{n-k}^{(n)}\delta_\tau (v^k)^2
 \le\sum_{l=1}^n\lambda_{n-l}(v^{l-\vartheta})^2
 +v^{n-\vartheta}\xi^n,\qquad n\ge 1,
\end{equation}
with a non-negative sequence $\{\xi^n\}_{n=1}^N$. If $\tau_{N}\le\bigl(2\pi_A\lambda_*\Gamma(2-\alpha_0)\bigr)^{-1/\alpha_0}$, then for $1\le n\le N$, we have
\begin{equation}\nonumber
 v^n\le 2E_{\alpha_0}\!\left(2\max\{1,\rho\}\pi_A\lambda_* t_n^{\alpha_0}\right)
 \big(v^0+\max_{1\le k\le n}\sum_{j=1}^kP_{k-j}^{(k)}\xi^j\big),
\end{equation}
where $E_{\alpha}(z)=\sum_{k=0}^{\infty}\frac{z^{k}}{\Gamma(1+k\alpha)}$ denotes the Mittag-Leffler function.
\end{lemma}

We proceed to establish the stability of the L2-1$_{\sigma}$ scheme \eqref{qwl011}--\eqref{qwl012}.

\begin{theorem}\label{thm3.3}
Let $\{U^n\}_{n=1}^{N}$ be the solution generated by
\eqref{qwl011}--\eqref{qwl012}. Then the scheme is stable in the sense that the following estimate holds for sufficiently small $\tau_N$:
\begin{equation*}
  \|U^n\| \leq C(T) \Big( \|U^0\| + \max\limits_{1\leq k \leq n}  \sum_{j=1}^{k} P^{(k)}_{k-j} \|F^{j-\vartheta}\|  \Big), \quad 1\le n\le N.
\end{equation*}
\end{theorem}

\begin{proof}
     Taking the inner product of \eqref{qwl011} with $2U^{n-\vartheta}$ yields
 \begin{align}
&2 \left( (D_{N}^{\alpha_0}U)^{n-\vartheta}, U^{n-\vartheta} \right)
+ 2  \|\nabla U^{n-\vartheta}\|^2 \nonumber\\
=& - 2\sum\limits_{j=1}^{n} \chi_{n,j} (U^{j-\vartheta},U^{n-\vartheta})
- 2\omega_{n-\vartheta}(U^{1-\vartheta}, U^{n-\vartheta}) 
+ 2 (F^{n-\vartheta},U^{n-\vartheta}). \nonumber\\
=&:\Theta_1^m + \Theta_2^m + \Theta_3^m.\label{zxc05}
\end{align}
We next examine each term in \eqref{zxc05}. First, \cite[Corollary~2.3]{Liao2} implies that
 \begin{align*}
      2\left( (D_{N}^{\alpha_0}U)^{n-\vartheta}, U^{n-\vartheta} \right)
     \geq  \sum_{k=1}^{n}A^{(n)}_{n-k} \delta_{\tau} (\|U^k\|^2),
\end{align*}
To estimate $\Theta_1^m$, we first invoke \eqref{qq1} and \eqref{eq2.10} with $\mu:=\frac{1+\alpha^*}{2}$ to yield
\begin{align}
    &|\chi_{n,n}| \leq C\int_{t_{n-1-\vartheta}}^{t_{n-\vartheta}}|\tilde{k}(t_{n-\vartheta}-s)|ds \leq C\int_{t_{n-1-\vartheta}}^{t_{n-\vartheta}}(t_{n-\vartheta}-s)^{-\mu}ds \leq c_0\delta_n^{1-\mu},  \nonumber \\
    &\sum\limits_{j=1}^{n-1}  |\chi_{n,j}| \leq C\int_{t_{1-\vartheta}}^{t_{n-\vartheta}}|\tilde{k}(t_{n-\vartheta}-s)| ds  \leq C\int_{t_{1-\vartheta}}^{t_{n-\vartheta}}(t_{n-\vartheta}-s)^{-\mu}ds \leq c_{1}.  \label{mm02}
\end{align}
Then we apply the Poincar\'{e} inequality ($\| U\|\leq c_{2}\|\nabla U\|$), Young's inequality and \eqref{mm02} to arrive at
\begin{align*}
\sum_{j=1}^{n} |\chi_{n,j}| \left\| U^{j-\vartheta} \right\| \left\| U^{n-\vartheta} \right\|
&\leq c_2^2 |\chi_{n,n}| \left\| \nabla U^{n-\vartheta} \right\|^2
+ \big[\varepsilon\left\| U^{n-\vartheta} \right\|^2c_1 + \frac{1}{4\varepsilon}\sum_{j=1}^{n-1} |\chi_{n,j}| \left\|  U^{j-\vartheta} \right\|^2 \big] \\
&\leq c_2^2 \left( c_0 \, \delta_n^{1-\mu} + \varepsilon \, c_1 \right) \left\| \nabla U^{n-\vartheta} \right\|^2
+ C_\varepsilon \sum_{j=1}^{n-1} |\chi_{n,j}| \left\| U^{j-\vartheta} \right\|^2 \\
&\leq \frac{1}{2}\left\| \nabla U^{n-\vartheta} \right\|^2
+ C_\varepsilon \sum_{j=1}^{n-1} |\chi_{n,j}| \left\|  U^{j-\vartheta} \right\|^2,
\end{align*}
where we used $\delta_n \leq (\frac{1}{4c_2^2 c_0})^{1/(1-\mu)}$ with $\varepsilon = \frac{1}{4c_2^2 c_1}$. Note that 
\begin{align*}
    |\chi_{n,j}| & \leq C \int_{t_{j-\vartheta-1}}^{t_{j-\vartheta}} |\tilde{k}(t_{n-\vartheta}-s) | ds + C \int_{t_{j-\vartheta}}^{t_{j-\vartheta+1}} |\tilde{k}(t_{n-\vartheta}-s) | ds \\
 & \leq  C\Big[ (t_{n-\vartheta}-t_{j-\vartheta-1})^{1-\mu} - (t_{n-\vartheta}-t_{j-\vartheta})^{1-\mu} \Big] 
  + C\Big[ (t_{n-\vartheta}-t_{j-\vartheta})^{1-\mu} - (t_{n-\vartheta}-t_{j-\vartheta+1})^{1-\mu} \Big].
\end{align*}
For the graded meshes with $\mu\in (0,1)$, it has been proven in \cite[Equation (4.6)]{ZheQiu} that 
\begin{align*}
   & \Big[ (t_n-t_j)^{1-\mu} - (t_n-t_{j+1})^{1-\mu} \Big] \leq C\frac{N^{-(1-\mu)}}{[n-(j+1)]^{\mu}} \leq c_3  \frac{N^{-(1-\mu)}}{(n-j)^{\mu}}, \quad 1\leq j \leq n-2, \\
   & \Big[ (t_n-t_j)^{1-\mu} - (t_n-t_{j+1})^{1-\mu} \Big]  = \tau_n^{1-\mu} \leq CN^{-(1-\mu)} \leq c_3 \frac{N^{-(1-\mu)}}{(n-j)^{\mu}}, \quad j = n-1.
\end{align*}
Thus, we obtain
\begin{align}\label{qe01}
   |\Theta_1^m| & \leq \left\| \nabla U^{n-\vartheta} \right\|^2 + c_4 \sum\limits_{j=1}^{n-1}  \frac{N^{-(1-\mu)}}{(n-j)^{\mu}}  \| U^{j-\vartheta}\|^2.
\end{align}
Next, we estimate $\Theta_2^m$ and $\Theta_3^m$. We apply $|\omega_{n-\vartheta}|\leq C$, Young's and Poincar\'{e} inequalities to obtain
\begin{align}
|\Theta_2^m| 
 \leq 2\big|\omega_{n-\vartheta}\big| \, \bigl\|U^{1-\vartheta}\bigr\| \bigl\|U^{n-\vartheta}\bigr\| &\leq 2c_2\big|\omega_{n-\vartheta}\big| \bigl\|U^{1-\vartheta}\bigr\| \bigl\|\nabla U^{n-\vartheta}\bigr\|  \nonumber\\
& 
\leq \frac{1}{2}\bigl\|\nabla U^{n-\vartheta}\bigr\|^2
+ c_5 \big|\omega_{n-\vartheta}\big|^2 \bigl\|U^{1-\vartheta}\bigr\|^2, \label{qe02}
\end{align}
and
\begin{equation}\label{qe03}
|\Theta_3^m| \leq 2 \|F^{n-\vartheta}\| \| U^{n-\vartheta}\|.
\end{equation}
We put \eqref{qe01}, \eqref{qe02} and \eqref{qe03} into \eqref{zxc05} to get
\begin{align}\label{KeyE}
    \sum_{k=1}^{n}A^{(n)}_{n-k} \delta_{\tau} (\|U^k\|^2)+ \frac{1}{2}  \|\nabla U^{n-\vartheta}\|^2 
     &\leq c_5\big|\omega_{n-\vartheta}\big|^2 \bigl\|U^{1-\vartheta}\bigr\|^2   
     \nonumber \\
     & \quad + c_4 \sum\limits_{j=1}^{n-1}  \frac{N^{-(1-\mu)}}{(n-j)^{\mu}}  \| U^{j-\vartheta}\|^2 + 2 \|F^{n-\vartheta}\| \| U^{n-\vartheta}\|.
\end{align}
We next discuss \eqref{KeyE} for the cases $n=1$ and $n\geq 2$, respectively. 

(i) First, for $n=1$ we have
\begin{equation*}
\begin{aligned}
|\omega_{1-\vartheta}|
&=\left|\int_0^{t_{1-\vartheta}}
\widetilde{k}(t_{1-\vartheta}-s)\,ds\right|\le C\int_0^{t_{1-\vartheta}}
(t_{1-\vartheta}-s)^{-\mu}\,ds=\frac{C}{1-\mu}t_{1-\vartheta}^{1-\mu}\\
&=\frac{C}{1-\mu}
\big[(1-\vartheta)TN^{-r}\big]^{1-\mu} \le CN^{-r(1-\mu)}.
\end{aligned}
\end{equation*}
Thus, by \eqref{KeyE} we yield
\begin{align*}
    A^{(1)}_0 \big( \|U^1\|^2 - \|U^0\|^2 \big) + \frac{1}{2} \|\nabla U^{1-\vartheta}\|^2  &\leq c_5 N^{-2r(1-\mu)} \bigl\|U^{1-\vartheta}\bigr\|^2   
     + 2 \|F^{1-\vartheta}\| \| U^{1-\vartheta}\| \\
     & \leq c_5c_2^2N^{-2r(1-\mu)}\bigl\|\nabla U^{1-\vartheta}\bigr\|^2 + 2\|F^{1-\vartheta}\| \big( \|U^0\| + \|U^1\| \big),
\end{align*}
which follows $c_5c_2^2N^{-2r(1-\mu)}\leq \frac{1}{2}$ to get $A^{(1)}_0 \big( \|U^1\|^2 - \|U^0\|^2 \big)\leq 2\|F^{1-\vartheta}\| \big( \|U^0\| + \|U^1\| \big)$, thus we obtain
\begin{align}\label{U1E}
    \|U^1\| \leq \|U^0\| + \frac{2}{A_0^{(1)}} \|F^{1-\vartheta}\| = \|U^0\| + 2P_0^{(1)} \, \|F^{1-\vartheta}\|.
\end{align}

(ii) Then for $n\geq 2$, we note that
\begin{equation*}
\begin{aligned}
|\omega_{n-\vartheta}|
&\le C\int_0^{t_{1-\vartheta}}
(t_{n-\vartheta}-s)^{-\mu}\,ds \le Ct_{1-\vartheta}
(t_{n-\vartheta}-t_{1-\vartheta})^{-\mu}\\
&=C(1-\vartheta)TN^{-r}
\left\{TN^{-r}
\left[(1-\vartheta)(n^r-1)
+\vartheta(n-1)^r\right]\right\}^{-\mu}\\
&\le CN^{-r(1-\mu)}(n-1)^{-r\mu}\le C\frac{N^{-(1-\mu)}}{(n-1)^\mu}.
\end{aligned}
\end{equation*}
This gives $|\omega_{n-\vartheta}|^2\leq c_6\frac{N^{-(1-\mu)}}{(n-1)^\mu}$, which combines \eqref{KeyE} to obtain
\begin{align*}
    \sum_{k=1}^{n}A^{(n)}_{n-k} \delta_{\tau} (\|U^k\|^2)
     &\leq \sum_{j=1}^n\lambda_{n-j}\| U^{j-\vartheta}\|^2 +2 \|F^{n-\vartheta}\| \| U^{n-\vartheta}\|,
\qquad n\geq 2,
\end{align*}
where $\lambda_0=0$ and $\lambda_j=(c_4+c_5c_6) \frac{N^{-(1-\mu)}}{j^{\mu}}$ for $1\le j\le n-1$. Here, 
\begin{align*}
\sum_{j=1}^{n}\lambda_{n-j}=\sum_{j=0}^{n-1}\lambda_j&=(c_4+c_5c_6) \sum\limits_{j=1}^{n-1}  \frac{N^{-(1-\mu)}}{(n-j)^{\mu}}  
\le (c_4+c_5c_6) \frac{1}{N^{(1-\mu)}}\sum\limits_{j=1}^{n-1}j^{-\mu}\\
& \le (c_4+c_5c_6) \frac{n^{(1-\mu)}}{N^{(1-\mu)}}\frac{1}{1-\mu}
\le \frac{c_4+c_5c_6}{1-\mu}
=:\lambda_*.
\end{align*}
We then take $v^{n}=\|U^{n}\|$ and $\xi^n=2\|F^{n-\vartheta}\|$ and apply Lemma \ref{alikgronwall} to establish
\begin{align*}
 \|U^n\| &\leq  2E_{\alpha_0}\!\left(2\max\{1,\rho\}\pi_A\lambda_* t_n^{\alpha_0}\right) \Big[ \|U^0\| + 2\max\limits_{1\leq k \leq n}  \sum_{j=1}^{k} P^{(k)}_{k-j} \|F^{j-\vartheta}\| \Big], \quad n\geq 2,
\end{align*}
which, together with \eqref{U1E}, finishes the proof. 
\end{proof}

\section{Error analysis of L2-1$_{\sigma}$ scheme}\label{sec4}

\subsection{Error estimate of semidiscrete L2-1$_{\sigma}$ scheme}

We deduce the convergence of the time-discrete L2-1$_{\sigma}$ scheme. Before that, we present the following preliminary lemmas.
\begin{lemma} \label{lem4.1}
  Based on the regularity result \eqref{regu}, we arrive at
   \begin{align*}
        \sum_{n=1}^{m}  P_{m-n}^{(m)} \left\|(R_1)^n\right\| \leq C(T) \, N^{-\min\{3-\alpha_0, \, r\alpha_0\}}, \quad 1\leq n \leq  m \leq N.
   \end{align*}
\end{lemma}
\begin{proof}
   We follow \cite[Remark 3.5]{Liao2} and \eqref{trunc} to get
\begin{align*}
      \sum_{n=1}^{m}  P_{m-n}^{(m)} \left\|(R_1)^n\right\| & \leq \pi_A \,  \Gamma(1-\alpha_0)  \max_{1\leq n\leq m} t_n^{\alpha_0} \left\|(R_1)^n\right\| \\
      & \leq C \max_{1\leq n\leq m}\, t_n^{\alpha_0} \,  \left( t_{n-\vartheta}^{-\alpha_0}\,N^{-\min\{3-\alpha_0, \, r\alpha_0\}} \right)  \leq C N^{-\min\{3-\alpha_0, \, r\alpha_0\}},
\end{align*}
which completes the proof.
\end{proof}

Then we estimate the truncation error term $(R_2)^n$ defined in \eqref{eq:R2} for $n\geq 1$.
The following lemma provides the desired bound.
\begin{lemma}\label{lem4.2}
Under the regularity assumption \eqref{regu}, the term $(R_2)^n$ satisfies
\begin{align*}
    \left\|(R_2)^n\right\|
    \le C t_n^{-\alpha_0}(1+\ln N) \, N^{-r(1+\alpha_0)},
    \quad 1\leq n\leq N .
\end{align*}
\end{lemma}
\begin{proof}
We first consider the case $n=1$. By virtue of the regularity estimate \eqref{regu}, we follow $t_{1-\vartheta}=(1-\vartheta)t_1$ and the estimate of $\|(R_{21})^1\|$ in \cite[Section 3]{Qiu1} to obtain
\begin{align*}
   \|(R_{2})^1\| & \leq  C\int_{0}^{t_{1-\vartheta}} \left|\tilde{k}(t_{1-\vartheta}-s)\right|  \Big( \int_{0}^{t_1} \|\p_{\theta} u(\cdot,\theta) \| d\theta \Big) ds \\
& \leq  C t_1^{\alpha_0} \Big[ -\ln(t_{1-\vartheta}) t_{1-\vartheta}^{1-\alpha_0} + \int_{0}^{t_{1-\vartheta}}(t_{1-\vartheta}-s)^{-\alpha_0} ds  \Big] \\
&  \leq C t_1^{-\alpha_0} N^{-r(1+\alpha_0)} (1+\ln N).
\end{align*}
For $n\geq 2$, we note that $t_{n-\vartheta}-t_{1-\vartheta}\geq t_{1-\vartheta}$. Therefore, for any $s\in(0,t_{1-\vartheta})$, then $|\tilde{k}(t_{n-\vartheta}-s)|
    \leq
    C t_{n-\vartheta}^{-\alpha_0}
    \bigl(1+|\ln t_{1-\vartheta}|\bigr)$.
With the regularity assumption \eqref{regu}, we obtain, for $n\geq2$,
\begin{align*}
   \|(R_{2})^n\| & \leq  C\int_{0}^{t_{1-\vartheta}} |\tilde{k}(t_{n-\vartheta}-s)|  \Big( \int_{0}^{t_1} \|\p_{\theta} u(\cdot,\theta) \| d\theta \Big) ds \\
& \leq Ct_{n-\vartheta}^{-\alpha_0} \, t_1^{\alpha_0+1} (1+\ln N) \leq Ct_n^{-\alpha_0} N^{-r(1+\alpha_0)} (1+\ln N).
\end{align*}
Collecting the estimates for $n=1$ and $n\geq2$, we complete the proof.
\end{proof}

\begin{lemma} \label{lem4.3}
  Under the regularity result \eqref{regu}, we have
   \begin{align*}
       \left\|(R_{3})^n\right\| \leq Ct_{n}^{-\alpha_0} \left(1+ \ln N \right) \,\Psi^N(\alpha_0,r; n), \quad 2\leq n \leq N,
   \end{align*}
where
\begin{align}\label{PPP}
    \Psi^N(\alpha_0,r; n):=
    \begin{cases}
        t_n^{(1+\alpha_0)-\frac{2}{r}}
    N^{-2}, & r(1+\alpha_0)>2,\\
        t_n^{(1+\alpha_0)-\frac{2}{r}}
   N^{-2}(1+\ln n),
        & r(1+\alpha_0)=2,\\
        N^{-r(1+\alpha_0)},
        & r(1+\alpha_0)<2.
    \end{cases}
\end{align}
\end{lemma}
\begin{proof}
Noting that $(R_3)^1=0$, we only need to estimate $(R_3)^n$ for $n\geq2$.

\textbf{(I) Estimate of $\|(R_{31})^n\|$.}  Using the definition of $(R_{31})^n$, we rewrite it as
\begin{align*}
       (R_{31})^n  & = \int_{t_{n-1-\vartheta}}^{t_{n-\vartheta}}\tilde{k}(t_{n-\vartheta}-s) \Big(  \int_{t_{n-1-\vartheta}}^{t_{n-\vartheta}} K(s;\theta) \p_{\theta}^2 u(x,\theta)d\theta \Big)  ds \\
      & \quad + \sum\limits_{j=2}^{n-1}\int_{t_{j-1-\vartheta}}^{t_{j-\vartheta}}\tilde{k}(t_{n-\vartheta}-s) \Big(  \int_{t_{j-1-\vartheta}}^{t_{j-\vartheta}} K(s;\theta) \p_{\theta}^2 u(x,\theta)d\theta \Big)  ds =: (R_{311})^n + (R_{312})^n.
\end{align*}
We first estimate $(R_{311})^n$. Using \eqref{regu} and \eqref{eq:Kj}, we obtain
\begin{align*}
   \|(R_{311})^n\|
   &\leq
   C\delta_n
   \int_{t_{n-1-\vartheta}}^{t_{n-\vartheta}}
   |\tilde{k}(t_{n-\vartheta}-s)|
   \left(
   \int_{t_{n-1-\vartheta}}^{t_{n-\vartheta}}
   \|\partial_\theta^2u(\cdot,\theta)\|d\theta
   \right)ds\\
   &\leq
   C\delta_n^2 t_{n-1-\vartheta}^{\alpha_0-2}
   \int_{t_{n-1-\vartheta}}^{t_{n-\vartheta}}
   (1+|\ln(t_{n-\vartheta}-s)|)
   (t_{n-\vartheta}-s)^{-\alpha_0}ds .
\end{align*}
By the change of variables $z=t_{n-\vartheta}-s$, we have
\begin{align*}
&\int_{t_{n-1-\vartheta}}^{t_{n-\vartheta}}
 |\ln(t_{n-\vartheta}-s)|
 (t_{n-\vartheta}-s)^{-\alpha_0}ds
\leq
C\delta_n^{1-\alpha_0}
(1+|\ln\delta_n|).
\end{align*}
Consequently, for $n\geq2$, we follow the estimate of $\|(R_{221})^n\|$ in \cite[Section 3]{Qiu1} to obtain
\begin{align*}
   \|(R_{311})^n\|
   &\leq
   C\delta_n^{3-\alpha_0}
   t_{n-\vartheta}^{\alpha_0-2}
   (1+|\ln\delta_n|) \leq
  C\tau_n^{3-\alpha_0}
   t_n^{2\alpha_0-2}
   t_n^{-\alpha_0}
   (1+|\ln\tau_n|)\\
   &\leq
   Ct_n^{-\alpha_0}(1+\ln N)
   t_n^{(1+\alpha_0)-\frac{3-\alpha_0}{r}}
   N^{-(3-\alpha_0)}.
\end{align*}
Next, we estimate $(R_{32})^n$. Using its definition, we rewrite it as
\begin{align*}
   (R_{312})^n & = \sum\limits_{j=\lceil n/2 \rceil+1}^{n-1}\int_{t_{j-1-\vartheta}}^{t_{j-\vartheta}}\tilde{k}(t_{n-\vartheta}-s) \Big(  \int_{t_{j-1-\vartheta}}^{t_{j-\vartheta}} K(s;\theta) \p_{\theta}^2 u(x,\theta)d\theta \Big)  ds \\
 & \quad + \sum\limits_{j=2}^{\lceil n/2 \rceil} \int_{t_{j-1-\vartheta}}^{t_{j-\vartheta}}\tilde{k}(t_{n-\vartheta}-s) \Big(  \int_{t_{j-1-\vartheta}}^{t_{j-\vartheta}} K(s;\theta) \p_{\theta}^2 u(x,\theta)d\theta \Big)  ds \\
& =: (R_{3121})^n + (R_{3122})^n,
\end{align*}
where $\lceil \cdot \rceil$ denotes the ceiling operator. We see that, for $2\le j \leq n-1$,
\begin{align*}
   \Big\| \int_{t_{j-1-\vartheta}}^{t_{j-\vartheta}}\tilde{k}(t_{n-\vartheta}-s) & \Big(  \int_{t_{j-1-\vartheta}}^{t_{j-\vartheta}} K(s;\theta) \p_{\theta}^2 u(\cdot,\theta) d\theta \Big)  ds  \Big\| \\
   & \leq C\delta_j \int_{t_{j-1-\vartheta}}^{t_{j-\vartheta}} (t_{n-\vartheta}-s)^{-\alpha_0} (1+|\ln(t_{n-\vartheta}-s)|) \int_{t_{j-1-\vartheta}}^{t_{j-\vartheta}}\theta^{\alpha_0-2} d\theta  ds \\
   & \leq C\delta_j^2 t_{j-\vartheta}^{\alpha_0-2} (1+|\ln(\delta_n)|) \int_{t_{j-1-\vartheta}}^{t_{j-\vartheta}} (t_{n-\vartheta}-s)^{-\alpha_0} ds.
\end{align*}
For $\lceil n/2\rceil\leq j\leq n-1$, the graded mesh property yields
$t_{j-\vartheta}\geq 2^{-r}t_{n-\vartheta}$,
and hence we apply the estimate of $\|(R_{2221})^n\|$ in \cite[Section 3]{Qiu1} to get
\begin{align*}
    \|(R_{3121})^n\| & \leq  \sum\limits_{j=\lceil n/2 \rceil+1}^{n-1}  \int_{t_{j-1-\vartheta}}^{t_{j-\vartheta}} |\tilde{k}(t_{n-\vartheta}-s)| \Big(  \int_{t_{j-1-\vartheta}}^{t_{j-\vartheta}} |K(s;\theta)|  \left\| \p_{\theta}^2 u(\cdot,\theta) \right\| d\theta  \Big)  ds  \\
  & \leq  C \delta_n^2 \, 2^{r(2-\alpha_0)}  t_{n-\vartheta}^{\alpha_0-2} \int_{t_{\lceil n/2 -\vartheta \rceil}}^{t_{n-1-\vartheta}} |\tilde{k}(t_{n-\vartheta}-s)|  ds.
\end{align*}
Therefore, we further yield for $n\geq 2$
\begin{align*}
   \|(R_{3121})^n\|
  & \leq  C \delta_n^2 \,  t_{n-\vartheta}^{2\alpha_0-2}  t_{n-\vartheta}^{-\alpha_0} \left(1+|\ln (\delta_n)|\right) t_{n-\vartheta}^{1-\alpha_0}  \leq  C \tau_n^2 \,  t_{n}^{\alpha_0-1}  t_{n}^{-\alpha_0} \left(1+|\ln (\tau_n)|\right)  \\[0.1in]
  &  \leq Ct_{n}^{-\alpha_0} \left(1+ \ln N \right) t_n^{(1+\alpha_0)-\frac{2}{r}}
   N^{-2}.
\end{align*}
For $2\leq j\leq \lceil n/2\rceil$, the graded mesh property implies $(t_{n-\vartheta}-t_{j-\vartheta})^{-\alpha_0}
\leq
C t_{n-\vartheta}^{-\alpha_0}$.
Thus we similarly use the estimate of $\|(R_{2222})^n\|$ in \cite[Section 3]{Qiu1} to arrive at 
\begin{align*}
    \|(R_{3122})^n\|
    &\leq
    \sum_{j=2}^{\lceil n/2\rceil}
    \int_{t_{j-1-\vartheta}}^{t_{j-\vartheta}}
    |\tilde{k}(t_{n-\vartheta}-s)|
    \left(
    \int_{t_{j-1-\vartheta}}^{t_{j-\vartheta}}
    |K(s;\theta)|
    \|\partial_\theta^2u(\cdot,\theta)\|
    d\theta
    \right)ds\\
    &\leq
    C\sum_{j=2}^{\lceil n/2\rceil}
    \int_{t_{j-1-\vartheta}}^{t_{j-\vartheta}}
    |\tilde{k}(t_{n-\vartheta}-s)|
    \delta_j^2
    t_{j-1-\vartheta}^{\alpha_0-2}ds\\
    &\leq
    C(1+|\ln\delta_n|)
    t_{n-\vartheta}^{-\alpha_0}
    \sum_{j=2}^{\lceil n/2\rceil}
    \left(\frac{j}{N}\right)^{-r(2-\alpha_0)}
    \frac{j^{3(r-1)}}{N^{3r}} .
\end{align*}
Consequently, we obtain
\begin{align*}
    \|(R_{3122})^n\|
    &\leq
    C(1+|\ln\tau_n|)
    t_n^{-\alpha_0}
    N^{-r(1+\alpha_0)}
    \sum_{j=2}^{\lceil n/2\rceil}
    j^{r(1+\alpha_0)-3}\\
    &\leq
    C(1+\ln N)\, t_n^{-\alpha_0}
    \times
    \Psi^N(\alpha_0,r; n)
\end{align*}
where $\Psi^N(\alpha_0,r; n)$ is defined in \eqref{PPP} and we have used the estimate
\begin{align}
\sum_{j=2}^{\lceil n/2\rceil}j^{r(1+\alpha_0)-3}
\leq C
\begin{cases}
n^{r(1+\alpha_0)-2},&
r(1+\alpha_0)>2,\\
\ln n,&
r(1+\alpha_0)=2,\\
1,&
r(1+\alpha_0)<2 .
\end{cases} \label{sumE}
\end{align}
Combining the estimates for $\|(R_{3121})^n\|$ and $\|(R_{3122})^n\|$, we obtain for $2\leq n\leq N$:
\begin{align*}
\|(R_{31})^n\|&\leq
Ct_n^{-\alpha_0}(1+\ln N)
\left[
t_n^{(1+\alpha_0)-\frac{2}{r}}
   N^{-2}
+\Psi^N(\alpha_0,r; n)
\right] \leq Ct_n^{-\alpha_0}(1+\ln N) \Psi^N(\alpha_0,r; n).
\end{align*}

\textbf{(II) Estimate of $\|(R_{32})^n\|$.}  
Recall that $\widetilde k=\widetilde g'$ and, by \eqref{qq1},
\begin{equation}\label{eq:R32-kernel-bound}
 |\tilde k(t)|\le C t^{-\alpha_0}(1+|\ln t|),
 \qquad 0<t\le T.
\end{equation}
For $1\le j\le N$, we define the interpolation error at the
shifted node by
\[
 e_j:=u(\cdot,t_{j-\vartheta})-u^{j-\vartheta}.
\]
Since $0\le p_j(s)\le 1$ on
$[t_{j-1-\vartheta},t_{j-\vartheta}]$,
the definitions of $\Pi_j$ and $\Lambda_j$ give
\begin{equation}\label{eq:R32-defect-identity}
 \Pi_j u(\cdot,s)-\Lambda_j u(\cdot,s)
 =p_j(s)e_{j-1}+[1-p_j(s)]e_j,
 \qquad 2\le j\le n.
\end{equation}
We first estimate $e_j$. The bound for $\partial_t^3u$
in \eqref{regu}, integrated from $t$ to $T$, yields
\begin{align}
 \|\partial_t^2u(\cdot,t)\|
 &\le \|\partial_t^2u(\cdot,T)\|
    +C\int_t^T\xi^{\alpha_0-3}\,d\xi
 \le Ct^{\alpha_0-2},
 \label{eq:R32-second-derivative}\\
 \|\partial_tu(\cdot,t)\|
 &\le \|\partial_tu(\cdot,T)\|
    +C\int_t^T\xi^{\alpha_0-2}\,d\xi
 \le Ct^{\alpha_0-1},
 \qquad 0<t\le T.
 \label{eq:R32-first-derivative}
\end{align}
The first shifted node requires separate treatment because
the second derivative may be singular at $t=0$.
Using $t_{1-\vartheta}=(1-\vartheta)t_1$ and
\eqref{eq:R32-first-derivative}, we have
\begin{align}
 \|e_1\|
 &=\bigl\|
 \vartheta[u(t_{1-\vartheta})-u(0)]
 +(1-\vartheta)[u(t_{1-\vartheta})-u(t_1)]
 \bigr\| \notag\\
 &\le C\int_0^{t_1}\xi^{\alpha_0-1}\,d\xi
 \le Ct_1^{\alpha_0}
 =CN^{-r\alpha_0}.
 \label{eq:R32-first-node}
\end{align}
For $j\ge2$, Taylor's formula with integral remainder,
as used in the definition of $(R_{32})^n$, gives
\begin{align*}
 e_j=
 \vartheta\int_{t_{j-1}}^{t_{j-\vartheta}}
 (t_{j-1}-\xi)\partial_\xi^2u(\cdot,\xi)\,d\xi
-(1-\vartheta)\int_{t_{j-\vartheta}}^{t_j}
 (t_j-\xi)\partial_\xi^2u(\cdot,\xi)\,d\xi.
\end{align*}
Consequently, by \eqref{eq:R32-second-derivative}, we get $\|e_j\|\le C\tau_j^2t_{j-1}^{\alpha_0-2}$ with $ j\ge2$.
For the graded mesh, we have
\begin{equation}\label{eq:R32-mesh-facts}
 \begin{aligned}
 \tau_j\le CN^{-r}j^{r-1},\quad
 \delta_j=(1-\vartheta)\tau_j+\vartheta\tau_{j-1}
 \le CN^{-r}j^{r-1},\quad
 t_{j-1}\ge 2^{-r}t_j,\qquad j\ge2.
 \end{aligned}
\end{equation}
Combining \eqref{eq:R32-first-node}--\eqref{eq:R32-mesh-facts}, we obtain
\begin{equation*}
 \|e_j\|\le CN^{-r\alpha_0}j^{r\alpha_0-2},
 \qquad 1\le j\le N.
\end{equation*}
Inserting this estimate into
\eqref{eq:R32-defect-identity} and using
$(j-1)^{r\alpha_0-2}\le Cj^{r\alpha_0-2}$
for $j\ge2$, we deduce that
\begin{equation}\label{eq:R32-interpolation-estimate}
 \begin{aligned}
 \|\Pi_j u(\cdot,s)-\Lambda_j u(\cdot,s)\|\le CN^{-r\alpha_0}j^{r\alpha_0-2}
 \le CN^{-2}t_j^{\alpha_0-2/r}
 \end{aligned}
\end{equation}
for $t_{j-1-\vartheta}\le s\le t_{j-\vartheta}$. We now split the sum defining $(R_{32})^n$ into the
recent and earlier history. Put $m=\lceil n/2\rceil$
and write
\begin{align}
 (R_{32})^n
 ={}&
 \sum_{j=m+1}^n
 \int_{t_{j-1-\vartheta}}^{t_{j-\vartheta}}
 \tilde k(t_{n-\vartheta}-s)
 [\Pi_j u(\cdot,s)-\Lambda_j u(\cdot,s)]\,ds
 \notag\\
 &+\sum_{j=2}^{m}
 \int_{t_{j-1-\vartheta}}^{t_{j-\vartheta}}
 \tilde k(t_{n-\vartheta}-s)
 [\Pi_j u(\cdot,s)-\Lambda_j u(\cdot,s)]\,ds
 =: (R_{321})^n+(R_{322})^n.
 \label{eq:R32-splitting}
\end{align}
For $m+1\le j\le n$, the graded mesh implies
$t_j\ge 2^{-r}t_n$. Thus,
\eqref{eq:R32-interpolation-estimate} and
\eqref{eq:R32-kernel-bound} yield
\begin{align*}
 \|(R_{321})^n\|
 &\le CN^{-2}t_n^{\alpha_0-2/r}
 \int_{t_{m-\vartheta}}^{t_{n-\vartheta}}
 |\tilde k(t_{n-\vartheta}-s)|\,ds
 \le CN^{-2}t_n^{\alpha_0-2/r}
 \int_0^{t_n}
 z^{-\alpha_0}(1+|\ln z|)\,dz
 \notag\\
 &\le C(1+|\ln t_n|)
 N^{-2}t_n^{1-2/r}
 \le Ct_n^{-\alpha_0}(1+\ln N)
 \bigl(N^{-2}t_n^{1+\alpha_0-2/r}\bigr).
\end{align*}
Moreover, the definition of $\Psi^N(\alpha_0,r;n)$
in \eqref{PPP} implies
\begin{equation*}
 N^{-2}t_n^{1+\alpha_0-2/r}
 \le C\Psi^N(\alpha_0,r;n),
 \qquad n\ge2.
\end{equation*}
Indeed, this is an equality when $r(1+\alpha_0)>2$.
When $r(1+\alpha_0)=2$, the left-hand side is
$N^{-2}\le CN^{-2}\ln n$.
When $r(1+\alpha_0)<2$, the negative exponent
$1+\alpha_0-2/r$ and $t_n\ge TN^{-r}$ give $N^{-2}t_n^{1+\alpha_0-2/r}
 \le CN^{-r(1+\alpha_0)}.$
It follows that
\begin{equation}\label{eq:R32-recent-final}
 \|(R_{321})^n\|
 \le Ct_n^{-\alpha_0}(1+\ln N)
 \Psi^N(\alpha_0,r;n).
\end{equation}
We next consider the earlier history.
For $n=2$, the second sum in
\eqref{eq:R32-splitting} is empty.
If $n\ge3$, then $m=\lceil n/2\rceil\le2n/3$.
Hence, for $2\le j\le m$ and
$t_{j-1-\vartheta}\le s\le t_{j-\vartheta}$,
\begin{align*}
 t_{n-\vartheta}-s
 &\ge t_{n-\vartheta}-t_{m-\vartheta}
 =(1-\vartheta)(t_n-t_m)
 +\vartheta(t_{n-1}-t_{m-1})
\ge(1-\vartheta)
 \bigl[1-(2/3)^r\bigr]t_n.
\end{align*}
Thus the kernel bound \eqref{eq:R32-kernel-bound}
gives $|\tilde k(t_{n-\vartheta}-s)|
 \le Ct_n^{-\alpha_0}(1+\ln N)$.
Using \eqref{eq:R32-interpolation-estimate}
and $\delta_j\le CN^{-r}j^{r-1}$, we obtain
\begin{align*}
 \|(R_{322})^n\|
 &\le Ct_n^{-\alpha_0}(1+\ln N)
 N^{-r\alpha_0}
 \sum_{j=2}^{m}j^{r\alpha_0-2}\delta_j
 \notag\\
 &\le Ct_n^{-\alpha_0}(1+\ln N)
 N^{-r(1+\alpha_0)}
 \sum_{j=2}^{m}j^{r(1+\alpha_0)-3},
\end{align*}
where the power sum satisfies \eqref{sumE}.
Since $t_n=T(n/N)^r$, the first case for \eqref{sumE} gives
\[
 N^{-r(1+\alpha_0)}
 n^{r(1+\alpha_0)-2}
 \le CN^{-2}t_n^{1+\alpha_0-2/r}.
\]
Therefore, in all three cases of \eqref{PPP}, we obtain
\begin{equation}\label{eq:R32-earlier-final}
 \|(R_{322})^n\|
 \le Ct_n^{-\alpha_0}(1+\ln N)
 \Psi^N(\alpha_0,r;n).
\end{equation}
Combining \eqref{eq:R32-recent-final} and
\eqref{eq:R32-earlier-final}, we conclude that
\begin{equation*}\label{eq:R32-final}
 \|(R_{32})^n\|
 \le Ct_n^{-\alpha_0}(1+\ln N)
 \Psi^N(\alpha_0,r;n),
 \qquad 2\le n\le N,
\end{equation*}
which, together with the bound for $(R_{31})^n$
in part (I), completes the proof.
\end{proof}

Thus, we further establish the following estimate.

\begin{lemma}\label{lem4.4}
Under the assumptions of Lemma \ref{lem01} and \eqref{regu}, it holds that
\begin{align*}
   \sum_{n=1}^{m}P_{m-n}^{(m)}
   \left\|(R_2)^n+(R_3)^n\right\|
   \leq
   C\ell_N \, \Theta^N(\alpha_0,r),
   \qquad 1\leq m\leq N,
\end{align*}
where the logarithmic factor $\ell_N=1+\ln N$ and
\begin{align}\label{PPP2}
\Theta^N(\alpha_0,r) :=
    \begin{cases}
        t_N^{(1+\alpha_0)-\frac{2}{r}}
    N^{-2}, & r(1+\alpha_0)>2,\\
   \ell_N \, N^{-2},
        & r(1+\alpha_0)=2,\\
        N^{-r(1+\alpha_0)},
        & r(1+\alpha_0)<2.
    \end{cases}
\end{align}
\end{lemma}

\begin{proof}
By Lemmas \ref{lem4.2} and \ref{lem4.3}, we use \eqref{PPP2} to obtain
\begin{align*}
\sum_{n=1}^{m}P_{m-n}^{(m)}
\left\|(R_2)^n+(R_3)^n\right\|
& \leq
C\ell_N
\sum_{n=1}^{m}
P_{m-n}^{(m)}t_n^{-\alpha_0} \big[ N^{-r(1+\alpha_0)}+\Psi^N(\alpha_0,r; n)\big] \\
&\leq C\ell_N
\Theta^N(\alpha_0,r) \sum_{n=1}^{m}
P_{m-n}^{(m)}t_n^{-\alpha_0}.
\end{align*}
It remains to estimate the last summation. By Lemma \ref{lem01}(ii), we complete the proof.
\end{proof}

\begin{remark}\label{rk4.5}
For the truncation error term $(R_4)^n$, we provide the following
estimate. For $n\geq1$ and $t_{1-\vartheta}=(1-\vartheta)t_1$, it follows
from \eqref{laperr} that
\begin{align*}
\|(R_4)^1\|
&\leq
C\int_0^{t_{1-\vartheta}}\theta^{\alpha_0-1}d\theta
+
C\int_{t_{1-\vartheta}}^{t_1}
(t_1-\theta)\theta^{\alpha_0-2}d\theta
\leq
Ct_1^{\alpha_0}
\leq
CN^{-r\alpha_0},
\end{align*}
and, for $n\geq2$,
\begin{align*}
\|(R_4)^n\|
&\leq
C\tau_n^2t_{n-1}^{\alpha_0-2}
\leq
C\tau_n^2t_n^{\alpha_0-2}
\leq
C
\frac{n^{r\alpha_0-2}}{N^{r\alpha_0-2}}
N^{-2}
\leq
CN^{-\min\{2, \, r\alpha_0\}} .
\end{align*}
Therefore, applying Lemma~\ref{lem01}(ii), we obtain
\begin{align*}
\sum_{n=1}^{m}
P_{m-n}^{(m)}
\|(R_4)^n\|
\leq
C N^{-\min\{2, \, r\alpha_0\}},
\qquad 1\leq m\leq N .
\end{align*}
\end{remark}

We next establish the convergence result of the L2-1$_{\sigma}$ scheme.

\begin{theorem}\label{thm3.9}
Let $u^n$ and $U^n$ denote the solutions of \eqref{qwl03_new} and
\eqref{qwl011}, respectively. Based on the regularity result \eqref{regu}, then for $1\leq n\leq N$, it holds that
\begin{align*}
    \|u^n-U^n\| \leq C \, \Pi^N(\alpha_0,r),
\end{align*}
where $\Pi^N(\alpha_0,r)$ is defined by 
\begin{equation}\label{eq:simplified-error}
\Pi^N(\alpha_0,r):= 
\begin{cases}
N^{-r\alpha_0},
& 1\le r<\dfrac{2}{\alpha_0},\\[2mm]
(1+\ln N)N^{-2},
& r\ge\dfrac{2}{\alpha_0}.
\end{cases}
\end{equation}
\end{theorem}

\begin{proof}
Let $\rho^n=u^n-U^n$ with $0\leq n\leq N$. Subtracting \eqref{qwl011} from \eqref{qwl010}, we obtain the following error equations
\begin{align}
(D_N^{\alpha_0}\rho)^{n-\vartheta} -\Delta\rho^{n-\vartheta}
&=
-\Big(\omega_{n-\vartheta}\rho^{1-\vartheta}
+\sum_{j=1}^{n}\chi_{n,j}\rho^{j-\vartheta}\Big)
+R^{n-\vartheta},
\quad n\geq1,
\label{lkx01}\\
\rho^0&=0.
\label{lkx02}
\end{align}
Applying Theorem \ref{thm3.3} to \eqref{lkx01}--\eqref{lkx02}, we obtain
\begin{align*}
\|\rho^n\|
&\leq
C(T)\Big(
\|\rho^0\|
+
\max_{1\leq j\leq n}
\sum_{l=1}^{j}P_{j-l}^{(j)}\|R^{l-\vartheta}\|
\Big)=C(T)
\max_{1\leq j\leq n}
\sum_{l=1}^{j}P_{j-l}^{(j)}\|R^{l-\vartheta}\|\\
&\leq
C(T)
\max_{1\leq j\leq n}
\sum_{l=1}^{j}P_{j-l}^{(j)}
\left(
\|(R_1)^l\|
+\|(R_2)^l+(R_3)^l\|
+\|(R_4)^l\|
\right).
\end{align*}
Combining Lemma \ref{lem4.1}, Lemma \ref{lem4.4}, and Remark
\ref{rk4.5}, we obtain
\begin{align*}
\|\rho^n\|
&\leq
C(T)
\left[
N^{-\min\{2,\, r\alpha_0\}}
+
\ell_N \, \Theta^N(\alpha_0,r) \right] \\
& \le C\times
\begin{cases}
N^{-r\alpha_0}+\ell_N N^{-r(1+\alpha_0)},
& 1\le r<\dfrac{2}{1+\alpha_0},\\[2mm]
N^{-\frac{2\alpha_0}{1+\alpha_0}}
+\ell_N^2N^{-2},
& r=\dfrac{2}{1+\alpha_0},\\[2mm]
N^{-r\alpha_0}+\ell_N N^{-2},
& \dfrac{2}{1+\alpha_0}<r<\dfrac{2}{\alpha_0},\\[2mm]
\ell_N N^{-2},
& r\ge\dfrac{2}{\alpha_0},
\end{cases}
\end{align*}
where $\ell_N:= 1+ \ln N$, which further gives
\begin{equation*}
\|\rho^n\|\le C\times
\begin{cases}
N^{-r\alpha_0},
& 1\le r<\dfrac{2}{\alpha_0},\\[2mm]
\ell_N N^{-2},
& r\ge\dfrac{2}{\alpha_0}.
\end{cases}
\end{equation*}
This completes the proof.
\end{proof}

\begin{remark}
     Here, we shall discuss the quadrature errors of the integral term in \eqref{eq:2.10}. We will derive the sharp error estimates for the quadrature errors in \eqref{eq:2.10}, i.e., the bound of $(R_I)^n:=(R_2)^n+(R_3)^n$. First, we use Lemmas \ref{lem4.2}--\ref{lem4.3} to obtain
\begin{align*}
\|(R_I)^n\|&\leq C \ell_N \; t_n^{-\alpha_0} \Psi^N(\alpha_0,r; n), \quad 2\leq n\leq N
\end{align*}
with $\|(R_I)^1\|\leq C \ell_N \; t_1^{-\alpha_0} N^{-r(1+\alpha_0)} \leq C \ell_N N^{-r}$, where $\Psi^N(\alpha_0,r; n)$ is defined in \eqref{PPP}. Then we further estimate $\|(R_I)^n\|$ by the following three parts.

\vskip 1mm
$\boxed{\text{Part I:}}$ For $n\geq 2$ and $r>\frac{2}{1+\alpha_0}$, we have
\begin{align*}
    t_n^{-\alpha_0} \,  \Psi^N(\alpha_0,r; n) \leq C t_n^{1-\frac{2}{r}} N^{-2} \leq C 
    \begin{cases}
        n^{r-2}N^{-r}, & \frac{2}{1+\alpha_0}< r < 2, \\
        N^{-2}, & r\geq 2.
    \end{cases}
\end{align*}

\vskip 1mm
$\boxed{\text{Part II:}}$ For $n\geq 2$ and $r=\frac{2}{1+\alpha_0}$, we get
\begin{align*}
    t_n^{-\alpha_0} \,  \Psi^N(\alpha_0,r; n) \leq C t_n^{1-\frac{2}{r}} N^{-2} \ln n \leq C ( n^{r-2} \ln n) N^{-r} \leq CN^{-r}. 
\end{align*}

\vskip 1mm
$\boxed{\text{Part III:}}$ For $n\geq 2$ and $1\leq r<\frac{2}{1+\alpha_0}$, we yield
\begin{align*}
    t_n^{-\alpha_0} \,  \Psi^N(\alpha_0,r; n) \leq C t_n^{-\alpha_0} N^{-r(1+\alpha_0)} \leq C n^{-r\alpha_0} N^{-r} \leq CN^{-r}. 
\end{align*}
We combine the above analysis of Part I--Part III to arrive at
\begin{align}
  \max\limits_{1\leq n \leq N}\|(R_I)^n\|&\leq C \ell_N \times 
    \begin{cases}
        N^{-r}, & 1\leq r < 2, \\
        N^{-2}, & r\geq 2.
    \end{cases}\label{eq.RI}
\end{align}
This gives the sharp estimate of the quadrature errors in \eqref{eq:2.10}. Next, we provide an example to verify this estimate. 
We set $T=1$ and take
\[
u(t)=t^{\alpha_0},
\qquad
\alpha(t)=\alpha_0+\frac{1}{10}\sin t.
\]
We examine the quadrature error in time
\[
(\widehat{R}_I)^n
:=
(\widetilde{k}*u)(t_{n-\vartheta})
-\Big(
\omega_{n-\vartheta}u^{1-\vartheta}
+\sum_{j=1}^{n}\chi_{n,j}u^{j-\vartheta}
\Big),
\quad
u^n:=u(t_n),
\]
and measure
\[
E_{\max}(N)
:=
\max_{1\le n\le N}|(\widehat{R}_I)^n|,
\qquad
E_P(N)
:=
\max_{1\le m\le N}
\sum_{n=1}^m
P_{m-n}^{(m)}|(\widehat{R}_I)^n|.
\]
Since $u(0)=0$ and $\widetilde{g}(t)\to0$ as $t\to0^+$, the exact convolution term can be evaluated by
\[
(\widetilde{k}*u)(t)
=
(\widetilde{g}*u')(t)
=
\alpha_0\int_0^t
\left[
\frac{(t-s)^{-\alpha(t-s)}}{\Gamma(1-\alpha(t-s))}
-\frac{(t-s)^{-\alpha_0}}{\Gamma(1-\alpha_0)}
\right]
s^{\alpha_0-1}\,ds.
\]
By \eqref{eq.RI} and Lemma~\ref{lem4.4}, respectively, we have 
\begin{equation}\label{zhnewadd}
E_{\max}(N)
\le
C\ell_N N^{-\min\{r, \, 2\}},
\qquad
E_P(N)
\le
C\ell_N\Theta^N(\alpha_0,r).
\end{equation}
For the error with the form $E(N)\sim \ell_NN^{-p}$, the convergence order satisfies
\begin{align*}
 \log_2\!\left(\frac{E(N)}{E(2N)}\right)
 =p-\log_2\!\left(\frac{1+\ln(2N)}{1+\ln N}\right)<p.
\end{align*}
And the term
$
\log_2\!\left(\frac{1+\ln(2N)}{1+\ln N}\right)
$
tends to $0$ as $N\to\infty$. The theoretical upper bound allows for logarithmic corrections, while numerical results show a trend of gradually approaching the corresponding algebraic order. Therefore, \eqref{zhnewadd} implies that
\begin{itemize}
  \item For $r=1$, the convergence orders of $E_{\max}(N)$ and $E_P(N)$ slowly approach $r$ and $r(1+\alpha_0)$.
  \item For $r=2/(1+\alpha_0)$, the convergence orders of $E_{\max}(N)$ and $E_P(N)$ slowly approach $r$ and $2$.
  \item For $r>2/(1+\alpha_0)$, the convergence orders of $E_{\max}(N)$ and $E_P(N)$ slowly approach $\min\{r, \, 2\}$ and $2$.
\end{itemize}
The numerical results for $\alpha_0=0.5$ in Table \ref{tab:R2-test} are used to verify the above predicted convergence behavior. It is clear that, the numerical convergence orders are slightly lower than the corresponding theoretical order $p$, and gradually approach them under mesh refinement for finite $N$.

\begin{table}[h]
  \centering\small
  \caption{Errors and convergence rates of the quadrature formula with $\alpha_0=0.5$.}
  \label{tab:R2-test}
  \begin{tabular}{cccccc}
    \toprule
    $r$ & $N$ & $E_{\max}(N)$ & Rate & $E_P(N)$ & Rate \\
    \midrule
    \multirow{5}{*}{$1$}
      & $2^{11}$  & $3.6439\times 10^{-6}$ & *      & $1.1216\times 10^{-7}$ & *      \\
      & $2^{12}$  & $2.3989\times 10^{-6}$ & 0.6031 & $4.5544\times 10^{-8}$ & 1.3002 \\
      & $2^{13}$  & $1.4879\times 10^{-6}$ & 0.6890 & $1.8185\times 10^{-8}$ & 1.3245 \\
      & $2^{14}$  & $8.8826\times 10^{-7}$ & 0.7443 & $7.1660\times 10^{-9}$ & 1.3435 \\
      & \text{Theory} & & $<1.00$ & & $< 1.50$ \\
    \midrule
    \multirow{5}{*}{$\frac{4}{3}=\frac{2}{1+\alpha_0}$}
      & $2^8$    & $8.4575\times 10^{-6}$ & *      & $8.4175\times 10^{-7}$ & *      \\
      & $2^9$    & $3.8755\times 10^{-6}$ & 1.1259 & $2.4150\times 10^{-7}$ & 1.8014 \\
      & $2^{10}$ & $1.7441\times 10^{-6}$ & 1.1519 & $6.8276\times 10^{-8}$ & 1.8226 \\
      & $2^{11}$ & $7.7391\times 10^{-7}$ & 1.1722 & $1.9071\times 10^{-8}$ & 1.8400 \\
      & \text{Theory} & & $<1.34$ & & $< 2.00$ \\
    \midrule
    \multirow{5}{*}{$\frac{8}{5}>\frac{2}{1+\alpha_0}$}
      & $2^8$    & $3.8442\times 10^{-6}$ & *      & $5.9361\times 10^{-7}$ & *      \\
      & $2^9$    & $1.4856\times 10^{-6}$ & 1.3717 & $1.5342\times 10^{-7}$ & 1.9520 \\
      & $2^{10}$ & $5.6178\times 10^{-7}$ & 1.4029 & $3.9308\times 10^{-8}$ & 1.9646 \\
      & $2^{11}$ & $2.0898\times 10^{-7}$ & 1.4266 & $1.0008\times 10^{-8}$ & 1.9737 \\
      & \text{Theory} & & $<1.60$ & & $< 2.00$ \\
    \bottomrule
  \end{tabular}
\end{table}

\end{remark}

\subsection{Analysis of fully discrete L2-1$_{\sigma}$ scheme}

In this subsection, we develop a fully discrete Galerkin finite element scheme
based on the time-discrete formulation \eqref{qwl011}--\eqref{qwl012}.
The stability and convergence properties of the fully discrete scheme are
established.

Let $\mathcal{T}_h$ be a quasi-uniform triangulation of $\Omega$ with mesh
size $h$, and let $S_h\subset H_0^1(\Omega)$ denote the finite element space
consisting of continuous piecewise linear functions. We introduce the Ritz
projection $R_h:H_0^1(\Omega)\rightarrow S_h$ defined by
\begin{align}
  (\nabla(R_h\varphi-\varphi),\nabla\psi)=0,
  \qquad \psi\in S_h,
  \label{yq05}
\end{align}
which satisfies the approximation property
\cite{Tho}
\begin{align}
  \|\partial_t^\ell(\varphi-R_h\varphi)\|
  \leq
  Ch^2\|\partial_t^\ell\varphi\|_{H^2(\Omega)},
  \qquad \ell=0,1 .
  \label{yq06}
\end{align}

Based on the time-discrete scheme \eqref{qwl011}--\eqref{qwl012}, the fully
discrete Galerkin finite element scheme is defined as follows: find
$U_h^n\in S_h$ such that
\begin{align}
   ( (D_N^{\alpha_0}U_h)^{n-\vartheta},\psi)
   +(\nabla U_h^{n-\vartheta},\nabla\psi)
   =
   -(I_N^\chi U_h^{n-\vartheta},\psi)
   +(F^{n-\vartheta},\psi),
   \quad \psi\in S_h ,
   \label{lkx001}
\end{align}
for $1\leq n\leq N$, where
\[
I_N^{\chi} U_h^{n-\vartheta}
=
\omega_{n-\vartheta}U_h^{1-\vartheta}
+\sum_{j=1}^n\chi_{n,j}U_h^{j-\vartheta}, \quad U_h^0=R_hu_0 .
\]
For the subsequent error analysis, we introduce the decomposition
\[
u(x,t_n)-U_h^n=\eta^n+\zeta^n,
\quad 0\leq n\leq N,
\]
where
\[
\eta^n:= \eta(t_n) = u(x,t_n)-R_hu(x,t_n),
\quad
\zeta^n=R_hu(x,t_n)-U_h^n .
\]
Combining \eqref{qwl010} and \eqref{lkx001}, and using the Ritz projection
property \eqref{yq05}, we obtain
\begin{align}
( (D_N^{\alpha_0}\zeta)^{n-\vartheta},\psi)
+(\nabla\zeta^{n-\vartheta},\nabla\psi)
=
-(I_N^\chi\zeta^{n-\vartheta},\psi)
+
(R^{n-\vartheta} -(D_N^{\alpha_0}\eta)^{n-\vartheta} - I_N^\chi\eta^{n-\vartheta}, \, \psi)
\label{lkx002}
\end{align}
for $\psi\in S_h$. We next establish the stability estimate and derive the error bound for the fully discrete finite element scheme.

\begin{theorem}
Let $U_h^n$ be the solution of the fully discrete scheme \eqref{lkx001}.
Then the following stability estimate holds:
\begin{align}
    \|U_h^n\|
    \leq
    C(T)
    \Big(
    \|U_h^0\|
    +
    \max_{1\leq k\leq n}
    \sum_{l=1}^{k}P_{k-l}^{(k)} \, \|F^{l-\vartheta}\|
   \Big),
    \quad 1\leq n\leq N .
    \label{lkx003}
\end{align}
Moreover, under the regularity assumption \eqref{regu}, the following error estimate is valid:
\begin{align}
    \|u^n-U_h^n\|
    \leq
    C(T)
    \left[
    \Pi^N(\alpha_0,r) +h^2
    \right],
    \quad 1\leq n\leq N,
    \label{lkx004}
\end{align}
where $\Pi^N(\alpha_0,r)$ is denoted by \eqref{eq:simplified-error}.
\end{theorem}
\begin{proof}
The stability estimate follows by taking $\psi=U_h^{n-\vartheta}$ in
\eqref{lkx001} and applying the argument of Theorem \ref{thm3.3},
which immediately yields \eqref{lkx003}.

For the error estimate, we take $\psi=\zeta^{n-\vartheta}$ in \eqref{lkx002}. Following \eqref{lkx003} and Theorem \ref{thm3.9}, we obtain
\begin{align*}
\|\zeta^n\|
&\leq C(T)
\Big(
\|\zeta^0\|
+
\max_{1\leq k\leq n}
\sum_{l=1}^{k}P_{k-l}^{(k)}\|R^{l-\vartheta}\|
+
\max_{1\leq k\leq n}
\sum_{l=1}^{k}P_{k-l}^{(k)} \left(
\|(D_N^{\alpha_0}\eta)^{l-\vartheta}\| + \|I_N^\chi \eta^{l-\vartheta}\| \right) \Big) \\
& \leq
C(T)
\left[
\Pi^N(\alpha_0,r)
+
\max_{1\leq k\leq n} \sum_{l=1}^{k}P_{k-l}^{(k)}
\left( \|(D_N^{\alpha_0}\eta)^{l-\vartheta}\| + \|I_N^\chi \eta^{l-\vartheta}\| \right)
\right].
\end{align*}
By the approximation property \eqref{yq06}, \eqref{regu}, and Lemma \ref{lem01}(i), we have
\begin{align*}
\max_{1\leq k\leq n} \sum_{l=1}^{k}P_{k-l}^{(k)} \|(D_N^{\alpha_0}\eta)^{l-\vartheta}\|
& \leq \max_{1\leq k\leq n} \sum_{l=1}^{k}P_{k-l}^{(k)} \sum_{j=1}^{l}A_{l-j}^{(l)} \int_{t_{j-1}}^{t_j}\|\p_s\eta(s) \| ds \\
& = \max_{1\leq k\leq n} \sum_{j=1}^{k} \Big(\sum_{l=j}^{k} P_{k-l}^{(k)} A_{l-j}^{(l)} \Big) \int_{t_{j-1}}^{t_j}\|\p_s\eta(s) \| ds\\
& = \max_{1\leq k\leq n} \int_{0}^{t_k}\|\p_s\eta(s) \| ds \leq C \, h^2 \max_{1\leq k\leq n}\int_{0}^{t_k} s^{\alpha_0-1}ds \leq Ch^2.
\end{align*}
It remains to estimate $\max_{1\leq k\leq n} \sum_{l=1}^{k}P_{k-l}^{(k)} \|I_N^\chi\eta^{l-\vartheta}\|$.
Using \eqref{yq06}, \eqref{weight1}, \eqref{regu}, \eqref{eq2.10}, and Lemma \ref{lem01}(ii), we obtain
\begin{align*}
\max_{1\leq k\leq n} \sum_{l=1}^{k}P_{k-l}^{(k)} \,  \|I_N^\chi\eta^{l-\vartheta}\|
&\leq \max_{1\leq k\leq n} \sum_{l=1}^{k}P_{k-l}^{(k)} \, \Big( |\omega_{l-\vartheta}| \|\eta^{1-\vartheta}\| +\sum_{j=1}^{l}
|\chi_{l,j}| \|\eta^{j-\vartheta}\| \Big)
\\
&\leq
\max_{1\leq k\leq n} \sum_{l=1}^{k}P_{k-l}^{(k)} \, \Big[  \max_{0\leq j\leq l}\|\eta^j\|
\, \Big( |\omega_{l-\vartheta}| + \sum_{j=1}^{l}|\chi_{l,j}| \Big) \Big]
\\
&\leq
\max_{1\leq k\leq n} \sum_{l=1}^{k}P_{k-l}^{(k)} \, \Big[ Ch^2\|u\|_{H^2}
\int_0^{t_{l-\vartheta}}(t_{l-\vartheta}-s)^{-\mu}\,ds \Big] \\
& \leq Ch^2 \max_{1\leq k\leq n} \sum_{l=1}^{k}P_{k-l}^{(k)} \leq Ch^2 \max_{1\leq k\leq n} \pi_A \, \beta_{1}(t_k).
\end{align*}
Combining the above estimates with $\max_{1\leq n \leq N}\|\eta(t_n)\|\leq Ch^2$, we obtain \eqref{lkx004}.
\end{proof}

\begin{corollary}\label{cor3.8}
    Based on the results of \eqref{lkx004}, we give the following corollary when $r\geq \frac{2}{\alpha_0}$:
\begin{align*}
        \|u^n-U_h^n\|
    \leq
    C(T)
    \left(
    \ell_N \, N^{-2} +h^2
    \right),
    \quad 1\leq n\leq N.
\end{align*}
\end{corollary}
\begin{proof}
    When $r\geq \frac{2}{\alpha_0}$, we follow \eqref{lkx004} and \eqref{eq:simplified-error} to complete the proof.
\end{proof}

\section{Numerical experiments}\label{sec5}

\subsection{Experimental setup}

Here, we conduct several numerical experiments to verify the theoretical results.
Throughout this section, we set $T=1$ and $\Omega=(0,1)^d$. To evaluate the convergence behavior of the proposed schemes, we employ the two-mesh principle \cite[p.~107]{Farrell} to define the discrete $L^2$ errors and the corresponding convergence rates as follows:
\begin{align*}
  \text{Err}_{\tau}^d(\tau,h)
 &=
 \Big(
 h^d
 \sum_{\boldsymbol{i}\in\mathcal I_h}
 \left|
 U^N_{\boldsymbol{i}}(\tau,h)
 -
 U^{2N}_{\boldsymbol{i}}\!\left(\tfrac{\tau}{2},h\right)
 \right|^2
 \Big)^{1/2}, \quad
 \text{Rate}_{\tau}^d
 =
 \log_2\left(
 \frac{\text{Err}_{\tau}^d(2\tau,h)}
 {\text{Err}_{\tau}^d(\tau,h)}
 \right), \\
  \text{Err}_{h}^d(\tau,h)
 &=
 \Big(
 h^d
 \sum_{\boldsymbol{i}\in\mathcal I_h}
 \left|
 U^N_{\boldsymbol{i}}(\tau,h)
 -
 U^{N}_{2\boldsymbol{i}}\!\left(\tau,\tfrac{h}{2}\right)
 \right|^2
 \Big)^{1/2}, \quad
 \text{Rate}_{h}^d
 =
 \log_2\left(
 \frac{\text{Err}_{h}^d(\tau,2h)}
 {\text{Err}_{h}^d(\tau,h)}
 \right),
\end{align*}
where
\[
\boldsymbol{i}=(i_1,\ldots,i_d),
\quad
\mathcal I_h
:=
\left\{
\boldsymbol{i}\in\mathbb N^d:
1\leq i_\ell\leq J-1,\ \ell=1,\ldots,d
\right\}.
\]
In the following experiments, we set $J=32$ for evaluating the temporal convergence rates, while
$N=32$ is fixed for assessing the spatial convergence rates.

\subsection{Convergence tests}

We give the following two examples for different dimensions to validate our analysis.

\vskip 1mm
\textbf{Example 1.} For $d=1$, we set $u_0=\sin (\pi x)$ and $f\equiv 1$, and the variable exponent $\alpha(t)=\alpha_0+\frac{1}{5}\sin (t)$ with $\alpha_0\in(0,\frac{4}{5})$.
The convergence results are reported in Tables~\ref{tab1}--\ref{tab2},
showing that the scheme attains second-order accuracy in both time and
space. These numerical results agree well with the theoretical prediction of Corollary \ref{cor3.8}. Besides, in Table \ref{tab1}, we present the numerical results for this problem obtained using the L1 scheme \cite{Qiu1}. It can be observed that, compared with the L1 scheme, our method achieves higher convergence rates and tends to yield smaller errors as the mesh is refined.

\begin{table}[ht]
    \center  \small
    \caption{Errors and convergence rates in time with $r=\frac{2}{\alpha_0}$ for Example 1.} \label{tab1}
  \resizebox{\textwidth}{!}{
    \begin{tabular}{ccccccccccccc}
      \toprule
   & & \multicolumn{2}{c}{$\alpha_0 =0.35$} &
     &\multicolumn{2}{c}{$\alpha_0 =0.5$} &
     &\multicolumn{2}{c}{$\alpha_0 =0.75$}\\
   \cmidrule{3-4}  \cmidrule{6-7} \cmidrule{9-10}
    &   $N$  & $\text{Err}_{\tau}^1(\tau,h)$ & $\text{Rate}_{\tau}^1$ & $N$  & $\text{Err}_{\tau}^1(\tau,h)$ & $\text{Rate}_{\tau}^1$ & $N$  & $\text{Err}_{\tau}^1(\tau,h)$ & $\text{Rate}_{\tau}^1$\\
      \midrule
   &     64   &  $4.4683 \times 10^{-5}$ &  *      &  64   & $3.8692 \times 10^{-5}$  &  *    &  64   & $2.7730 \times 10^{-5}$  &  *    \\
Our scheme
   &     128  &  $1.1683 \times 10^{-5}$ &  1.94   &  128  & $9.9696 \times 10^{-6}$  &  1.96 &  128  & $7.1407 \times 10^{-6}$  &  1.96 \\
   &     256  &  $2.9926 \times 10^{-6}$ &  1.96   &  256  & $2.5435 \times 10^{-6}$  &  1.97 &  256  & $1.8282 \times 10^{-6}$  &  1.97 \\
   &     512  &  $7.6262 \times 10^{-7}$ &  1.97   &  512  & $6.4459 \times 10^{-7}$  &  1.98 &  512  & $4.6605 \times 10^{-7}$  &  1.97 \\
\midrule
   &     64   &  $1.6337 \times 10^{-5}$ &  *      &  64   & $3.5370 \times 10^{-5}$  &  *    &  64   & $9.3921 \times 10^{-5}$  &  *    \\
L1 scheme \cite{Qiu1}
   &     128  &  $4.9456 \times 10^{-6}$ &  1.72   &  128  & $1.1722 \times 10^{-5}$  &  1.59 &  128  & $3.6990 \times 10^{-5}$  &  1.34 \\
   &     256  &  $1.4884 \times 10^{-6}$ &  1.73   &  256  & $3.9301 \times 10^{-6}$  &  1.58 &  256  & $1.4954 \times 10^{-5}$  &  1.31 \\
   &     512  &  $4.4354 \times 10^{-7}$ &  1.75   &  512  & $1.3248 \times 10^{-6}$  &  1.57 &  512  & $6.1282 \times 10^{-6}$  &  1.29 \\
      \bottomrule
    \end{tabular}
    }
\end{table}

\begin{table}[ht]
    \center \small
    \caption{Errors and convergence rates in space with $r=\frac{2}{\alpha_0}$ for Example 1.} \label{tab2}
  \begin{tabular}{ccccccccccccccccccc}
      \toprule
    & \multicolumn{2}{c}{$\alpha_0 =0.2$} &
     &\multicolumn{2}{c}{$\alpha_0 =0.4$} &
     &\multicolumn{2}{c}{$\alpha_0 =0.6$}\\
   \cmidrule{2-3}  \cmidrule{5-6} \cmidrule{8-9}
       $J$  & $\text{Err}_{h}^1(\tau,h)$ & $\text{Rate}_{h}^1$ & $J$  & $\text{Err}_{h}^1(\tau,h)$ & $\text{Rate}_{h}^1$& $J$  & $\text{Err}_{h}^1(\tau,h)$ & $\text{Rate}_{h}^1$\\
      \midrule
        32   &  $5.3408 \times 10^{-4}$ &    *    &  32    & $5.2261 \times 10^{-4}$  &    *    &  32    & $5.0771 \times 10^{-4}$  &    *    \\
        64   &  $1.3528 \times 10^{-4}$ &  1.98   &  64    & $1.3245 \times 10^{-4}$  &  1.98   &  64    & $1.2877 \times 10^{-4}$  &  1.98 \\
        128  &  $3.4035 \times 10^{-5}$ &  1.99   &  128   & $3.3332 \times 10^{-5}$  &  1.99   &  128   & $3.2420 \times 10^{-5}$  &  1.99 \\
        256  &  $8.5355 \times 10^{-6}$ &  2.00   &  256   & $8.3604 \times 10^{-6}$  &  2.00   &  256   & $8.1331 \times 10^{-6}$  &  2.00 \\
      \bottomrule
    \end{tabular}
\end{table}

\textbf{Example 2.}  Let $d=2$, $u_0=\sin (\pi x)\sin (\pi y)$ and $f\equiv 1$. We choose
\begin{align*}
  \alpha(t)=  \alpha_T + \big( \alpha_0 - \alpha_T \big) (1-t/T),
\end{align*}
which satisfies $\alpha(0) =\alpha_0$ and $\alpha(T)=\alpha_T$. The convergence results in Tables~\ref{tab3}--\ref{tab4} demonstrate second-order convergence of the scheme in both the temporal and spatial directions, thereby confirming the theoretical results.

\begin{table}[ht]
    \center  \small
    \caption{Errors and convergence rates in time with $r=\frac{2}{\alpha_0}$ for Example 2.} \label{tab3}
    \begin{tabular}{cccccccccccc}
      \toprule
    & \multicolumn{2}{c}{$\alpha_0=0.4$, $\alpha_T=0.8$} &
     &\multicolumn{2}{c}{$\alpha_0=0.6$, $\alpha_T=0.4$} &
     &\multicolumn{2}{c}{$\alpha_0=0.8$, $\alpha_T=0.1$}\\
  \cmidrule{2-3}  \cmidrule{5-6} \cmidrule{8-9}
      $N$  & $\text{Err}_{\tau}^2(\tau,h)$ & $\text{Rate}_{\tau}^2$ & $N$  & $\text{Err}_{\tau}^2(\tau,h)$ & $\text{Rate}_{\tau}^2$ & $N$  & $\text{Err}_{\tau}^2(\tau,h)$ & $\text{Rate}_{\tau}^2$\\
      \midrule
     32   &  $1.0292 \times 10^{-4}$ &  *      &  32   & $4.8427 \times 10^{-5}$  &  *    &  32    & $5.9445 \times 10^{-5}$  &  *    \\
     64   &  $2.7752 \times 10^{-5}$ &  1.89   &  64   & $1.2462 \times 10^{-5}$  &  1.96 &  64    & $1.5405 \times 10^{-5}$  &  1.95 \\
     128  &  $7.2064 \times 10^{-6}$ &  1.95   &  128  & $3.1762 \times 10^{-6}$  &  1.97 &  128   & $3.9109 \times 10^{-6}$  &  1.98 \\
     256  &  $1.8385 \times 10^{-6}$ &  1.97   &  256  & $8.0430 \times 10^{-7}$  &  1.98 &  256   & $9.8333 \times 10^{-7}$  &  1.99 \\
      \bottomrule
    \end{tabular}
\end{table}

\begin{table}[ht]
    \center  \small
    \caption{Errors and convergence rates in space with $r=\frac{2}{\alpha_0}$ for Example 2.} \label{tab4}
  \begin{tabular}{ccccccccccccccccccc}
      \toprule
    & \multicolumn{2}{c}{$\alpha_0=0.3$, $\alpha_T=0.7$} &
     &\multicolumn{2}{c}{$\alpha_0=0.5$, $\alpha_T=0.3$} &
     &\multicolumn{2}{c}{$\alpha_0=0.7$, $\alpha_T=0.1$}\\
   \cmidrule{2-3}  \cmidrule{5-6} \cmidrule{8-9}
       $J$  & $\text{Err}_{h}^2(\tau,h)$ & $\text{Rate}_{h}^2$ & $J$  & $\text{Err}_{h}^2(\tau,h)$ & $\text{Rate}_{h}^2$& $J$  & $\text{Err}_{h}^2(\tau,h)$ & $\text{Rate}_{h}^2$\\
      \midrule
        32   &  $3.9424 \times 10^{-5}$ &    *    &  32    & $9.2456 \times 10^{-5}$  &    *    &  32    & $1.0883 \times 10^{-4}$  &    *    \\
        64   &  $9.9970 \times 10^{-6}$ &  1.98   &  64    & $2.3329 \times 10^{-5}$  &  1.99   &  64    & $2.7440 \times 10^{-5}$  &  1.99 \\
        128  &  $2.5074 \times 10^{-6}$ &  2.00   &  128   & $5.8454 \times 10^{-6}$  &  2.00   &  128   & $6.8742 \times 10^{-6}$  &  2.00 \\
        256  &  $6.2733 \times 10^{-7}$ &  2.00   &  256   & $1.4622 \times 10^{-6}$  &  2.00   &  256   & $1.7194 \times 10^{-6}$  &  2.00 \\
      \bottomrule
    \end{tabular}
\end{table}





\section*{Appendix: Proof of the expression for $\widetilde{y}(t)$}

Based on $\displaystyle\widetilde{y}(t)=\int_0^t\widetilde{g}(s)ds$, we derive the explicit representation of $\widetilde{y}(t)$.

\begin{proof}
By the definition of $\widetilde{y}(t)$ and changing the order of
integration, we have
\[
\begin{aligned}
\widetilde{y}(t)
&=
\int_0^t
\int_0^s
\frac{s^{-\alpha(z)}}{\Gamma(1-\alpha(z))}
\left[
-\alpha'(z)\ln s
+\bar{\gamma}(1-\alpha(z))\alpha'(z)
\right]dzds
\\
&=
\int_0^t
\int_z^t
\frac{s^{-\alpha(z)}}{\Gamma(1-\alpha(z))}
\left[
-\alpha'(z)\ln s
+\bar{\gamma}(1-\alpha(z))\alpha'(z)
\right]dsdz .
\end{aligned}
\]
For fixed $z\in(0,t)$, let $a=\alpha(z)$ and $a'=\alpha'(z)$. Then the inner integral can be written as
\[
I(z,t)
=
\frac{a'}{\Gamma(1-a)}
\int_z^t
s^{-a}
\left[
-\ln s+\bar{\gamma}(1-a)
\right]ds .
\]
Using $\int s^{-a}ds=\frac{s^{1-a}}{1-a}$ and $\int s^{-a}\ln s\,ds
= \frac{s^{1-a}}{1-a}
\left( \ln s-\frac{1}{1-a}
\right)$,
we obtain
\[
\begin{aligned}
I(z,t)
=
\frac{a'}{\Gamma(1-a)}
\Bigg[
&
-\frac{t^{1-a}}{1-a}
\left(
\ln t-\frac{1}{1-a}
\right)
+\frac{z^{1-a}}{1-a}
\left(
\ln z-\frac{1}{1-a}
\right)
+\frac{\bar{\gamma}(1-a)}{1-a}
\left(
t^{1-a}-z^{1-a}
\right)
\Bigg].
\end{aligned}
\]
Substituting $a=\alpha(z)$ gives
\[
\begin{aligned}
\widetilde{y}(t)
&=
\int_0^t
\frac{\alpha'(z)}
{\Gamma(1-\alpha(z))}
\Bigg[
\frac{z^{1-\alpha(z)}}{1-\alpha(z)}
\left(
\ln z-\frac{1}{1-\alpha(z)}
\right)
-\frac{t^{1-\alpha(z)}}{1-\alpha(z)}
\left(
\ln t-\frac{1}{1-\alpha(z)}
\right)
\\
&\qquad\qquad\qquad\qquad\qquad
+\frac{\bar{\gamma}(1-\alpha(z))}
{1-\alpha(z)}
\left(
t^{1-\alpha(z)}
-z^{1-\alpha(z)}
\right)
\Bigg]dz .
\end{aligned}
\]
Equivalently, introducing $\widetilde{\beta}(\theta;z)
=
\frac{\theta^{1-\alpha(z)}}{1-\alpha(z)}
\left[
\bar{\gamma}(1-\alpha(z))
-\ln\theta
+\frac{1}{1-\alpha(z)}
\right]$,
we obtain the compact representation
\[
\widetilde{y}(t)
=
\int_0^t
\frac{\alpha'(z)}
{\Gamma(1-\alpha(z))}
\left[
\widetilde{\beta}(t;z)
-
\widetilde{\beta}(z;z)
\right]dz.
\]
Moreover, we have $\theta^{1-\alpha(z)}
\ln\theta\rightarrow0$ as $\theta\rightarrow0^+$, and thus $\widetilde{\beta}(\theta;z)\rightarrow0$ as $\theta\rightarrow0^+$.
This completes the derivation of the single-integral representation of
$\widetilde{y}(t)$.
\end{proof}

\section*{Declaration}

\small

\vskip 2mm
\noindent\textbf{Conflict of interest} The authors declare that they have no known competing financial interests.


\vskip 2mm
\noindent\textbf{Funding}
 This work was supported by the National Natural Science Foundation of China (No.~126011058), the China Postdoctoral Science Foundation (No.~2024M762459), the Natural Science Foundation of Hubei Province (No.~2025AFB109), and the Postdoctor Project of Hubei Province (No.~2025HBBSHCXB021).

\vskip 2mm
\noindent\textbf{Data Availability} The datasets are available from the corresponding author upon reasonable request.


\end{document}